\documentclass[pdflatex,sn-mathphys-ay]{sn-jnl}
\usepackage{amsmath,amssymb,amsthm,mathtools}
\usepackage{enumitem,booktabs,microtype,needspace}
\usepackage{comment}
\newcommand{\confedit}[1]{{#1}} 
\hypersetup{pdftitle={A characterization of k-linear Stein–Weiss inequalities},
 pdfauthor={Yongliang Zhou; Hanwei Yang; Huaixing Wang}}
\newcommand{\R}{\mathbb R}
\newcommand{\dd}{\,\mathrm d}
\newcommand{\eps}{\varepsilon}
\newcommand{\abs}[1]{\lvert#1\rvert}
\newcommand{\norm}[1]{\lVert#1\rVert}
\newcommand{\Bball}{\mathbb B}
\newcommand{\ind}{\mathbf 1}
\DeclareMathOperator{\supp}{supp}

\theoremstyle{thmstyleone}
\newtheorem{theorem}{Theorem}[section]
\newtheorem{lemma}[theorem]{Lemma}
\newtheorem{proposition}[theorem]{Proposition}
\newtheorem{corollary}[theorem]{Corollary}
\theoremstyle{thmstylethree}
\newtheorem{definition}[theorem]{Definition}
\theoremstyle{thmstyletwo}
\newtheorem{remark}[theorem]{Remark}
\newtheorem{example}[theorem]{Example}
\numberwithin{equation}{section}
\setlist[enumerate]{leftmargin=*,itemsep=4pt}
\allowdisplaybreaks[1]
\begin{document}
\title{A characterization of \(k\)-linear Stein--Weiss inequalities}
\author*[1]{\fnm{Yongliang} \sur{Zhou}}\email{zhouyongliang@hrbeu.edu.cn}
\author[1]{\fnm{Hanwei} \sur{Yang}}
\author[1]{\fnm{Huaixing} \sur{Wang}}
\affil*[1]{\orgname{Harbin Engineering University},
  \orgaddress{\city{Harbin}, \country{China}}}

\abstract{We characterize the strong-type $k$-linear Stein--Weiss
	inequalities on $\mathbb R^n$ for every $k\ge2$ and all
	$1\le p_i\le\infty$. The kernel is a product of arbitrary
	real powers of $|x_i|$ and $|x_i-x_j|$.
	When a cluster of points shrinks to the origin, both
	types of factors contribute to the scaling of the kernel.
	When it shrinks to a nonzero point, only the pairwise
	distances within the cluster affect the scaling.
	Our criterion combines homogeneity and local integrability
	at collisions with separate bounds for these two types
	of concentration.
	An index set is critical if the corresponding bound
	holds with equality.
	For nested sets $U\subsetneq V$ that are critical for
	the same type of concentration, we require
	$\sum_{i\in V\setminus U}1/p_i\ge1$.
	We allow $U=\varnothing$ only in the test at the origin.
	If $p_i=1$, the singleton $\{i\}$ is critical away
	from the origin.
	We prove local estimates for the pairwise kernel using
	the merge trees produced by Kruskal's algorithm.
	At the $L^\infty$ endpoint, one step is to contract
	subtrees whose leaves all have infinite exponents.
	Finally, we sum over dyadic annuli centered at the
	origin to obtain the weighted inequality.}
\maketitle
\clearpage
\begingroup
\small
\tableofcontents
\endgroup
\clearpage

\section{Introduction and main results}\label{sec:main}

\subsection{The problem and main results}\label{subsec:problem}

Let $n\ge1$ be the spatial dimension and $k\ge2$ the number of integration
variables. Set $S=\{1,\ldots,k\}$. For a real symmetric matrix
$A=(\alpha_{ij})_{i,j\in S}$, consider the multilinear form
\begin{equation}\label{eq:weighted-form}
 \Lambda_A(f_1,\ldots,f_k)=
 \int_{(\R^n)^k}
 \prod_{i\in S}f_i(x_i)\abs{x_i}^{-\alpha_{ii}}
 \prod_{i<j}\abs{x_i-x_j}^{-\alpha_{ij}}\dd x_1\cdots\dd x_k.
\end{equation}
The diagonal entries of $A$ specify the powers at the origin, and its
off-diagonal entries specify the powers of the pairwise distances.
All these powers may be real. For \(i\in S\), let \(1\le p_i\le\infty\), and let \(p_i'\) denote the Hölder conjugate exponent of \(p_i\), so that
$1/p_i+1/p_i'=1$
with the convention \(1/\infty=0\).
We ask which matrices $A$ and exponents $(p_i)_{i\in S}$ yield
the weighted multilinear fractional integral inequality
\begin{equation}\label{eq:main-bound}
 \Lambda_A(\abs{f_1},\ldots,\abs{f_k})
 \le C\prod_{i\in S}\norm{f_i}_{L^{p_i}(\R^n)}
\end{equation}
for all $f_i\in L^{p_i}(\R^n)$ with a finite constant $C$
independent of the functions.

When $k=2$, $\alpha_{11}=\alpha_{22}=0$ and
$\alpha_{12}=\lambda$, \eqref{eq:main-bound} reduces to
the Hardy--Littlewood--Sobolev inequality.
For $1<p_1,p_2<\infty$, this inequality holds if and only if
$0<\lambda<n$ and $1/p_1+1/p_2+\lambda/n=2$.
See \citet{Stein70} and \citet{Lieb83}. Stein and Weiss~\citeyearpar{SW58} established the
$n$-dimensional power-weighted extension, with bilinear kernel
$|x_1|^{-\alpha_{11}}|x_1-x_2|^{-\alpha_{12}}|x_2|^{-\alpha_{22}}$.
Its boundedness reflects homogeneity, integrability at the origin and
the diagonal, and the balance between the two origin powers.
Shi, Wu and Yan~\citeyearpar{SWY14} subsequently gave a necessary and
sufficient formulation using product and convolution estimates in
Lorentz spaces, also treating Lebesgue exponents outside the interior
range.

The Stein--Weiss inequality has also been studied in
several related settings. Wang~\citeyearpar{Wang21}
extended it to strong fractional integrals on products
of Euclidean spaces.
For radial power
weights and $1<p\le q<\infty$, he proved that the weighted
$L^p$-to-$L^q$ estimate is equivalent to a Muckenhoupt condition
tested on products of cubes.
Related developments include sharp constants for the
Hardy--Littlewood--Sobolev inequality and weighted estimates
\citep{Lieb83,Beckner08b,Beckner08a,CL08,WSY14},
as well as the existence of extremizers \citep{Lieb83,CLT19}.
For related questions of compactness and stability,
see \citet{Frank24}.

For multilinear forms, setting the diagonal powers to zero gives the
correlation kernel $\prod_{i<j}|x_i-x_j|^{-\alpha_{ij}}$.
Beckner~\citeyearpar{Beckner95} established sharp multilinear inequalities
in conformally balanced families, with extremizers and a
spherical-integral expression for the optimal constant. In the
trilinear case, Grafakos and Morpurgo~\citeyearpar{GM99} evaluated a
three-fold Selberg integral and obtained an explicit sharp constant
in the conformal family with
$\alpha_{12}+\alpha_{13}+\alpha_{23}=n$.
Wu and Yan~\citeyearpar{WY16} developed a multilinear Stein--Weiss lemma
that represents norms of homogeneous, rotation-invariant positive
multilinear operators by explicit kernel integrals. Their applications
include generalized Hardy--Littlewood--Sobolev, Hilbert and Hardy
inequalities, and in particular the multilinear case $\sum_{i=1}^k 1/p_i=1$.

Iosevich, Palsson, Wyman and Zhai~\citeyearpar{IPWZ25} studied multilinear
forms obtained by assigning a common kernel $K(x_i,x_j)$ to each
edge $\{i,j\}$ of a connected graph $G$. For $K(x,y)=|x-y|^{-s}$
with $0<s<n$, the resulting kernel is
$\prod_{\{i,j\}\in E(G)}|x_i-x_j|^{-s}$, a special case of the
kernel in~\eqref{eq:weighted-form} with all origin powers zero.
Their Theorem~1.6 shows that if the integral operator with kernel $K$
is universally $L^p$-improving, then for every tree $G$ the associated
form is bounded for some exponents satisfying $\sum_{i=1}^k 1/p_i>1$.

A central question for general correlation kernels is to
determine the full range of admissible exponents.
For unweighted kernels with nonnegative pair powers,
Shi, Wu and Yan~\citeyearpar{SWY19} stated a characterization
in Theorem~1.1 using homogeneity, strict integrability
conditions for collision clusters, and proper-subset
conditions with an equality alternative.
They also studied endpoint operator estimates and the
relation between kernel integrability and spherical Selberg integrals.
Their use of Brascamp--Lieb estimates in Lorentz spaces connects this
problem with the structural theory of multilinear inequalities of
Bennett, Carbery, Christ and Tao~\citeyearpar{BCCT08}, in which scaling and
subspace restrictions govern finiteness and critical subspaces organize
the analysis.

Zhou, Deng, Wu and Yan~\citeyearpar{ZDWY22} studied the weighted form
\eqref{eq:weighted-form} for real symmetric matrices. Their
Theorem~1.3 gives a complete criterion for the star family, in which
the only pair interactions are $|x_1-x_j|^{-\alpha_{1j}}$, $j\ge2$.
For a general matrix they obtained necessary conditions in
Theorem~3.1 and sufficient conditions in Theorem~1.4.
Zhou, Xu and Wu~\citeyearpar{ZXW26} subsequently treated the trilinear
Stein--Weiss form, including several endpoint regimes for the Lebesgue exponents, and
stated a necessary and sufficient criterion for exponents
strictly between one and infinity in Theorem~1 of their Section~3.

For every $k\ge2$, \citet[Theorem~1.1]{Zhou27} characterized
\eqref{eq:main-bound} when all diagonal and off-diagonal exponents
are nonnegative and $1<p_i<\infty$. His criterion tests every pair
of nested sets that are critical for concentration at the origin.
We extend the characterization to arbitrary real kernel
exponents and the full range $1\le p_i\le\infty$.

When the powers at the origin may have either sign,
concentration at the origin alone no longer captures all
the restrictions on boundedness.
A cluster may shrink towards the origin, in which case
both the origin weights and the pairwise distances
contribute to the scaling of the kernel.
It may also shrink about a nonzero point, where the origin
weights remain bounded above and below by positive constants.
Moreover, when one critical cluster is contained in another
of the same type, the functions indexed by their difference
must control the sum over the intervening scales.
We introduce notation that records both types of
concentration and the corresponding critical increments.



For $J\subseteq S$ write
\begin{align}
 P(J)&=\sum_{i\in J}\frac1{p_i},&
 L_i&=n\left(1-\frac1{p_i}\right)=\frac{n}{p_i'},&
 L(J)&=\sum_{i\in J}L_i=n(\abs{J}-P(J)),\label{eq:notation-L}\\
 D(J)&=\sum_{i\in J}\alpha_{ii},&
 B(J)&=\sum_{\substack{i<j\\i,j\in J}}\alpha_{ij}.&&\label{eq:notation-B}
\end{align}
Define the anchored and free deficits, respectively, by
\begin{equation}\label{eq:deficits}
 a(J)=L(J)-D(J)-B(J),\qquad b(J)=L(J)-B(J).
\end{equation}
All sums over the empty set are zero. 
A set \(J\subseteq S\) is anchored critical if \(a(J)=0\) and free critical if \(b(J)=0\).
The first notion describes concentration at the fixed origin.
The second describes concentration about a freely chosen center.

The main result is the following characterization.
\begin{theorem}\label{thm:main}
For $1\le p_i\le\infty$ $(i\in S)$, the bound \eqref{eq:main-bound} holds if and only if the following six
conditions hold simultaneously:
\begin{enumerate}[label=\textnormal{(C\arabic*)},ref=C\arabic*]
\item\label{c:scale} $a(S)=0$.
\item\label{c:collision} $B(J)<n(\abs{J}-1)$ for every $J\subseteq S$
with $\abs{J}\ge2$.
\item\label{c:anchor} $a(J)\ge0$ for every $J\subseteq S$.
\item\label{c:free} $b(J)\ge0$ for every $J\subseteq S$.
\item\label{c:ac} If $\varnothing\subseteq U\subsetneq V\subseteq S$
and $a(U)=a(V)=0$, then $P(V\setminus U)\ge1$.
\item\label{c:fc} If $\varnothing\subsetneq U\subsetneq V\subseteq S$ and $b(U)=b(V)=0$, then $P(V\setminus U)\ge1$.
\end{enumerate}
The constant depends only on $n,k,p_1,\ldots,p_k$ and $A$.
In particular, these conditions imply absolute convergence
for all real- or complex-valued functions
$f_i\in L^{p_i}(\R^n)$.
\end{theorem}

\begin{remark}\label{rem:immediate}
Since $a(\varnothing)=a(S)=0$, condition~\ref{c:ac} gives $P(S)\ge1$. Thus at most $k-1$ of the exponents $p_i$ can be infinite, and if
exactly $k-1$ are infinite, the remaining exponent must equal one.
Also $b(S)=D(S)$ by homogeneity, so \ref{c:free} gives $D(S)\ge0$.
If $p_i>1$, equality $a(\{i\})=0$ would violate \ref{c:ac} for
$(\varnothing,\{i\})$, and equality $a(S\setminus\{i\})=0$ would violate
it for $(S\setminus\{i\},S)$. Thus, for such an $i$,
\[
 \alpha_{ii}<L_i,\qquad \alpha_{ii}+\sum_{j\ne i}\alpha_{ij}>L_i.
\]
For $p_i=1$ these two arguments give only the non-strict bounds.
In this case $b(\{i\})=L_i=0$, so every free critical set
$V\supsetneq\{i\}$ must satisfy $P(V\setminus\{i\})\ge1$.
For any nonempty free critical set $V$, condition~\ref{c:collision} gives
$P(V)>1$ if $\abs{V}\ge2$, while $P(V)=1$ if $V$ is a singleton.
When all $p_i>1$, every singleton has positive free deficit and only
sets $U$ of size at least two can occur in~\ref{c:fc}.
\end{remark}

To compare Theorem~\ref{thm:main} with
\citet[Theorem~1.1]{Zhou27}, observe that Zhou's $d(J)$
and $R(J)$ equal $a(J)/n$ and $P(J)$, respectively.
Thus \textup{(G1)}--\textup{(G4)} correspond to
\ref{c:scale}, \ref{c:collision}, \ref{c:anchor}
and~\ref{c:ac}, in that order.
If $\alpha_{ii}\ge0$ for every $i$, then
\ref{c:anchor} gives
\[
0\le a(J)\le a(J)+D(J)=b(J)\qquad(J\subseteq S).
\]
This proves \ref{c:free}. Every free critical set is then
anchored critical, so \ref{c:ac} implies~\ref{c:fc}.
This reduction to four conditions remains valid for arbitrary
real pair powers and the full range $1\le p_i\le\infty$.
When $D(J)<0$, however, the free deficit $b(J)$ may vanish
or become negative even if $a(J)>0$.
The example following Corollary~\ref{thm:bilinear-endpoints}
shows that \ref{c:fc} can fail even when
\ref{c:scale}--\ref{c:ac} hold.

The verification of \ref{c:ac} and~\ref{c:fc} can be
simplified. The argument of
\citet[Proposition~1.3]{Zhou27} applies separately to the
anchored and free critical sets.
In each family, it suffices to consider pairs
$U\subsetneq V$ with no intermediate critical set of the
same family, subject to $U\ne\varnothing$ in~\ref{c:fc}.
Indeed, every critical inclusion can be decomposed into
such steps, and the reciprocal sums of the disjoint
increments add.
Equality may hold at successive steps, as illustrated by
Example~\ref{ex:six-endpoint}.

In particular, if $p_i>1$, condition~\ref{c:fc} rules out
two nonempty free critical sets that differ by the single
index $i$. This observation explains the equality restrictions
in the following special cases.

For the star with center $1$ and leaves $i=2,\ldots,k$,
Theorem~\ref{thm:main} recovers the criterion of Zhou, Deng, Wu and
Yan~\citeyearpar[Theorem~1.3]{ZDWY22} when $1<p_i<\infty$ for all $i$.
Adding a leaf $i$ to a set containing
$1$ changes its free deficit by $\frac{n}{p_i'}-\alpha_{1i}$.
Thus the minimum over such sets is attained at
$U=\{1\}\cup\{2\le i\le k:\alpha_{1i}>\frac{n}{p_i'}\}$.
Every nonempty set of leaves has positive free deficit.
Using homogeneity, we can therefore write~\ref{c:free} as
\[
 b(U)=\alpha_{11}-\sum_{i=2}^k
 \max\left\{\frac{n}{p_i'}-\alpha_{ii}-\alpha_{1i},-\alpha_{ii}\right\}\ge0.
\]
Suppose equality holds. Since $b(\{1\})=\frac{n}{p_1'}>0$, the set
$U$ contains at least one leaf. If $\alpha_{1i}=\frac{n}{p_i'}$ for
some leaf $i$, then $i\notin U$ and $b(U\cup\{i\})=b(U)=0$.
Condition~\ref{c:fc} would then require $P(\{i\})=1/p_i\ge1$,
a contradiction. Conversely, if no such leaf exists, $U$ 
is the unique minimizer of \(b\) among nonempty subsets of \(S\)
and hence the only nonempty free critical set.
Thus~\ref{c:fc} gives precisely the equality clause
in~\citet[(1.10)]{ZDWY22}.

The same argument explains the additional restriction needed
in the trilinear case. For $k=3$ and $1<p_i<\infty$, the
conditions (3.1)--(3.7) of
\citet[Section~3, Theorem~1]{ZXW26} require a supplement
when the origin powers may have either sign. By~\ref{c:free},
\[
\alpha_{ij}\le L_i+L_j
=n\left(2-\frac1{p_i}-\frac1{p_j}\right)
\qquad(i\ne j).
\]
This inequality must be strict when
$D(S)=\alpha_{11}+\alpha_{22}+\alpha_{33}=0$.
Indeed, equality would make both $\{i,j\}$ and $S$ free
critical. Their difference consists of the remaining index
$\ell$, so \ref{c:fc} would require $1/p_\ell\ge1$,
a contradiction.
Corollaries~\ref{cor:trilinear} and~\ref{prop:four-reduction}
give the full criteria for three and four functions when
$1<p_i\le\infty$.


We now return to the bilinear case. We first consider
$1<p_1,p_2<\infty$ and then examine the Lebesgue endpoints.
\begin{corollary}
\label{cor:bilinear}
For $k=2$ and $1<p_1,p_2<\infty$, write $\alpha=\alpha_{11}$, $\beta=\alpha_{22}$ and
$\lambda=\alpha_{12}$. The six conditions of
Theorem~\ref{thm:main} are equivalent to
\begin{gather*}
 \alpha+\beta+\lambda=\frac{n}{p_1'}+\frac{n}{p_2'},\qquad
 \frac1{p_1}+\frac1{p_2}\ge1,\qquad \alpha+\beta\ge0,
 \label{eq:bilinear-conditions}\\
 \alpha<\frac{n}{p_1'},\qquad\beta<\frac{n}{p_2'},\qquad\lambda<n.
 \nonumber
\end{gather*}
\end{corollary}

With $p=p_1$ and $q=p_2'$, the conditions in
Corollary~\ref{cor:bilinear} are equivalent to the hypotheses under
which \citet[Theorems~$B^*$ and~$B_2^*$, pp.~504--505]{SW58} proved their
weighted fractional integral inequality.

\begin{corollary}\label{thm:bilinear-endpoints}
Use the notation of Corollary~\ref{cor:bilinear}, and suppose that at
least one of $p_1,p_2$ equals $1$ or $\infty$. After a possible interchange
of the two labels, \eqref{eq:main-bound} holds exactly in the following cases:
\begin{enumerate}[label=\textnormal{(\roman*)}]
\item $p_1=p_2=1$ and $\alpha=\beta=\lambda=0$;
\item $p_1=1$, $1<p_2\le\infty$, and, with $L_2=n/p_2'$,
\[
 \alpha+\beta+\lambda=L_2,\qquad
 \alpha<0,\qquad \beta<L_2,\qquad \lambda<L_2.
\]
\end{enumerate}
\end{corollary}
\begin{proof}
By \ref{c:ac} applied to $\varnothing\subsetneq S$, we have $P(S)\ge1$.
If one exponent is infinite, the other must therefore be one. After
interchanging the labels if necessary, we may assume $p_1=1$.
If $p_2=1$ as well, then $L_1=L_2=0$. The anchored singleton bounds
give $\alpha,\beta\le0$, and $b(S)\ge0$ gives $\lambda\le0$.
Homogeneity forces their sum to vanish, so all three powers are zero.
Conversely, for zero powers the integral factors, proving \textup{(i)}.

Now let $p_2>1$. By \ref{c:scale}, $\alpha+\beta+\lambda=L_2$.
Since $P(\{2\})=1/p_2<1$, condition~\ref{c:ac} rules out
$a(\{1\})=0$ for the pair $(\{1\},S)$ and $a(\{2\})=0$ for
$(\varnothing,\{2\})$. Hence \ref{c:anchor} gives
$a(\{1\})=-\alpha>0$ and $a(\{2\})=L_2-\beta>0$.
Also $b(\{1\})=0$, so \ref{c:fc} rules out $b(S)=0$ for the pair
$(\{1\},S)$. By \ref{c:free}, $b(S)=L_2-\lambda>0$.

Conversely, under \textup{(ii)} homogeneity holds and $\lambda<L_2\le n$
gives \ref{c:collision}. Both anchored singleton deficits
are positive, so $(\varnothing,S)$ is the only nested pair
of anchored critical sets.
For this pair, \ref{c:ac} holds since $P(S)\ge1$.
The only nonempty free critical set is $\{1\}$, since $b(\{2\})=L_2>0$
and $b(S)>0$. Thus all six conditions of Theorem~\ref{thm:main} hold.
\end{proof}

For the bilinear endpoint criteria, see \citet[Theorems~B--D]{WSY14}.
Wu, Shi and Yan also give the sharp constants for cases~\textup{(i)}
and~\textup{(ii)} in their Theorems~1.3 and~1.1, respectively.

To see why \ref{c:fc} must include singletons, take
$(p_1,p_2)=(1,2)$ and $(\alpha,\beta,\lambda)=(-n/4,n/4,n/2)$.
These parameters satisfy \ref{c:scale}--\ref{c:ac}. Both $\{1\}$ and
$S$ are free critical, and their increment has reciprocal sum
$P(\{2\})=1/2<1$. Thus \ref{c:fc} fails and the form is unbounded.

More generally, suppose that $p_1=\cdots=p_{k-1}=1$ and
$1<p_k\le\infty$. The only increment that can violate
\ref{c:ac} or~\ref{c:fc} is $\{k\}$, since every other
nonempty increment contains an index $i$ with $p_i=1$.
Corollary~\ref{cor:many-l1} gives a complete criterion
for every $k\ge2$ when at least $k-1$ exponents equal one.
In particular, if all $p_i=1$, boundedness is equivalent
to the vanishing of all powers.
\subsection{Proof strategy and conventions}\label{subsec:proof}

The proof of sufficiency proceeds in two steps.
We first use \ref{c:collision}, \ref{c:free} and~\ref{c:fc}
to establish a uniform local estimate for the kernel
formed by the pairwise distances.
We then incorporate the weights at the origin and use
\ref{c:scale}, \ref{c:anchor} and~\ref{c:ac}
to sum over the scales at which clusters join the
component containing the origin.

We write $\Bball(z,R)$ for the open Euclidean ball of radius $R$ centered
at $z$, and $\omega_n=\abs{\Bball(0,1)}$ for the volume of the unit
ball. The notation $\norm{f}_p$ denotes the $L^p(\R^n)$ norm. A function
supported in a ball is understood to vanish almost everywhere outside it.

For a nonempty finite ordered label set $I$, write
$y_I=(y_i)_{i\in I}\in(\R^n)^I$ for a labelled configuration of points
in $\R^n$, and $\dd y_I=\prod_{i\in I}\dd y_i$ for product Lebesgue
measure. The collision set and the space of configurations with pairwise
distinct points are, respectively,
\[
 \Delta_I=\bigcup_{\substack{i,j\in I\\i<j}}
             \{y_I\in(\R^n)^I:y_i=y_j\},
 \qquad
 \mathcal X_I=(\R^n)^I\setminus\Delta_I.
\]
For a nonempty $J\subseteq S$, the local kernel at a configuration
$x_J=(x_i)_{i\in J}\in\mathcal X_J$ is
\begin{equation}\label{eq:local-kernel}
 K_J(x_J)=\prod_{\substack{i<j\\i,j\in J}}\abs{x_i-x_j}^{-\alpha_{ij}}.
\end{equation}
We set $K_J=0$ on $\Delta_J$. For functions $g_i$ supported in a common
ball $\Bball(z,R)$, the local estimate takes the form
\begin{equation}\label{eq:local-template}
 \int_{(\R^n)^J} K_J(x_J)\prod_{i\in J}\abs{g_i(x_i)}\dd x_J
 \le C_JR^{b(J)}\prod_{i\in J}\norm{g_i}_{p_i}.
\end{equation}
For $\abs{J}\ge2$, Theorem~\ref{thm:local} shows that this estimate
holds uniformly in $z$ and $R$ whenever conditions
\ref{c:collision}, \ref{c:free} and \ref{c:fc} hold on $J$.
For a singleton, $K_J=1$ and the estimate follows from H\"older's
inequality on the ball.

\citet[Lemma~3.3 and Proposition~3.5]{Zhou27} uses symmetric decreasing
rearrangement to bring the centers of the exterior kernels together
and thereby recombine a restriction with its weighted quotient.
For $\alpha_{ij}<0$, the factor $\abs{x_i-x_j}^{-\alpha_{ij}}$ increases with distance,
so this rearrangement argument does not apply directly.
We use two-sided comparisons of distances, which allow either sign
of the exponent.

To prove \eqref{eq:local-template} for $\abs{J}\ge2$, we partition
$\mathcal X_J$ into the finitely many Borel cells of
Lemma~\ref{lem:kruskal}.
For each configuration $x_J\in\mathcal X_J$, we apply Kruskal's
algorithm to the complete graph on $J$, with edge lengths
$\abs{x_i-x_j}$ and ties resolved by a fixed order on the labelled
pairs. Two configurations belong to the same cell precisely when the
algorithm accepts the same edges in the same order. Thus the successive
mergers are fixed on each cell. Since the functions are supported in
$\Bball(z,R)$, only the part of each cell in $\Bball(z,R)^J$ contributes
to the integral in~\eqref{eq:local-template}.

The successive mergers define a rooted full binary tree on $J$,
which we call the merge tree. We identify each node with the set
of leaf labels below it. The root is $J$, and the leaves are the
singletons $\{i\}$, $i\in J$. Each internal node has exactly two
children, namely, the two components whose merger creates it.
A node is called proper if it is distinct from the root.
Thus a proper internal node is an internal node other than the
root. In particular, each child of the root is either a leaf
or a proper internal node.


There are two cases, according to whether the merge tree
contains a proper free critical node.
Suppose first that every proper node, including each
singleton leaf, has positive free deficit.
We then use the tree estimate of
Theorem~\ref{thm:diameter-tree}, which is based on
successive potential estimates along representative edges.
When $b(J)>0$, infinite exponents can be replaced by
sufficiently large finite exponents on the given ball.
When $b(J)=0$, we may need to contract a subtree whose
leaves all have infinite exponents or to integrate out an
infinite-exponent leaf attached directly to the root.
Theorem~\ref{thm:strict-cell} gives the resulting cell estimate.

Suppose next that the merge tree contains a proper
free critical node $U$.
We follow the component containing $U$ through its
successive mergers and estimate the integral over the
coordinates outside $U$.
Condition~\ref{c:fc} controls the scale sums between
successive free critical components through
Lemma~\ref{lem:zero-gap-sum}.
We then integrate over $U$, using the local estimate
for fewer labels or the $L^1$ norm when $U$ is a singleton.
This is the argument of Proposition~\ref{prop:critical-core}.
Strong induction on the number of labels yields the
local estimate of Theorem~\ref{thm:local}.

The passage from the local estimate to the weighted
inequality uses a similar argument.
We adjoin the fixed point $y_0=0$ and set
$y_i=x_i$ for $i\in S$. 
The collision set and its complement
in the free coordinates are
\[
 \begin{aligned}
 \Delta_S^0
   &=\Delta_S\cup\bigcup_{i\in S}\{x_S\in(\R^n)^S:x_i=0\},\\
 \mathcal X_S^0
   &=(\R^n)^S\setminus\Delta_S^0
    =\{x_S\in\mathcal X_S:x_i\ne0\text{ for every }i\in S\}.
 \end{aligned}
\]
Applying Kruskal's algorithm to the augmented configuration $(0,x_S)$
partitions $\mathcal X_S^0$ into cells. Only the coordinates $x_S$ are
integrated. To complete the proof of Theorem~\ref{thm:main}, we follow
the component containing the origin on each cell and sum over the scales
at which the other components join it. 
Dropping the ordering constraints at the interior zeros
of the anchored deficit gives an upper bound that factors
over the segments between consecutive zeros.
If consecutive zeros occur at
sets of free labels $U\subsetneq V$, condition~\ref{c:ac} gives
$P(V\setminus U)\ge1$ for the intervening scale sum. Lemma~\ref{lem:zero-gap-sum} again gives the required
scale estimate, now with the anchored deficits in place
of the free deficits.

The collision sets $\Delta_I$ and $\Delta_S^0$ have Lebesgue measure zero
in their respective coordinate spaces, since each is a finite union of
linear subspaces of codimension $n$. We set the weighted kernel to zero
on $\Delta_S^0$. These conventions and changes to the functions on null
sets leave the integrals unchanged. The proofs use nonnegative functions
and extended Lebesgue integrals over all free coordinates unless a domain
is specified. Tonelli's theorem justifies the rearrangements before
finiteness is known. Applying the bounds to absolute values gives absolute
convergence for real- or complex-valued functions. Constants may depend
on the fixed exponents, dimension, finite label set and geometric cell,
and are uniform in the functions, centers and radii.

Section~\ref{sec:necessity} compares our criterion with
the five necessary conditions of
\citet[Theorem~3.1]{ZDWY22} and proves the necessity of
\ref{c:anchor}--\ref{c:fc} by concentration tests.
Section~\ref{sec:strict} develops the
geometry and estimates for strict merge cells,
Section~\ref{sec:critical} handles critical components and proves
the local estimate, and Section~\ref{sec:globalization} completes
the proof of Theorem~\ref{thm:main}.
Appendix~\ref{sec:explicit} gives explicit criteria for
three and four functions when all $p_i>1$.
It also treats arbitrary $k\ge2$ when at least
$k-1$ exponents equal one. 

\section{Necessary conditions}\label{sec:necessity}


For real symmetric $A$ and $1\le p_i\le\infty$,
\citet[Theorem~3.1]{ZDWY22} established five necessary
conditions for \eqref{eq:main-bound}.
Table~\ref{tab:necessary} restates them in our notation
and relates them to the conditions of Theorem~\ref{thm:main}.
The comparisons in rows~(ii) and~(v) use $a(S)=0$
from row~(i). In row~(v), $J$ is a nonempty proper
subset of $S$.

\begin{table}[htbp]
\caption{Earlier necessary conditions and their counterparts in Theorem~\ref{thm:main}}
\label{tab:necessary}
\begin{tabular}{@{}p{0.07\linewidth}p{0.50\linewidth}p{0.32\linewidth}@{}}
\toprule
Item & Earlier necessary condition & Source in Theorem~\ref{thm:main}\\
\midrule
(i) & $a(S)=0$. & \ref{c:scale}.\\[3pt]
(ii) & $P(S)\ge1$. & \ref{c:ac} for $(U,V)=(\varnothing,S)$.\\[3pt]
(iii) & $D(S)\ge0$. & \ref{c:scale} and \ref{c:free} at $S$.\\[3pt]
(iv) & $B(J)<n(|J|-1)$ for $|J|\ge2$. & \ref{c:collision}.\\[3pt]
(v) & $a(J)\ge0$. If $a(J)=0$, then\newline
       $P(J)\ge1$, $P(S\setminus J)\ge1$.
    & \ref{c:anchor} and \ref{c:ac} for $(\varnothing,J)$ and $(J,S)$.\\
\bottomrule
\end{tabular}
\end{table}
By homogeneity $b(S)=D(S)$, so item~(iii) is the full-set case of
the free-deficit condition. Three further tests are needed in the
general case.

\begin{enumerate}[label=\textnormal{(\alph*)}]
\item \emph{Free deficits on proper subsets.}
For proper $J$ with $|J|\ge2$, concentration about a fixed nonzero point
forces $b(J)\ge0$. The corresponding inequality at the origin involves
$a(J)$, and $b(J)=a(J)+D(J)$ can be smaller than $a(J)$ for signed
origin powers. For a singleton $b(\{i\})=L_i\ge0$, with equality
precisely at $p_i=1$.

\item \emph{Increments between proper anchored critical sets.}
For each nonempty proper anchored critical set $J$, row~(v) tests the two
increments $\varnothing\subsetneq J$ and $J\subsetneq S$.
Condition~\ref{c:ac} also tests $U\subsetneq V$ when both sets are
nonempty, proper and anchored critical.
Example~\ref{ex:five-counterexample} exhibits a failure of this
additional requirement.

\item \emph{Free critical increments.}
Condition~\ref{c:fc} requires $P(V\setminus U)\ge1$ for every
$\varnothing\ne U\subsetneq V\subseteq S$ with $b(U)=b(V)=0$.
The earlier list contains no equality test for this geometry. A free
critical singleton can now serve as $U$.
\end{enumerate}

When all $p_i>1$, five is the smallest number of functions for which
two nonempty proper anchored critical sets $U\subsetneq V$ can pass
the separate tests in row~(v) of Table~\ref{tab:necessary}.
Indeed, $P(U)\ge1$ and $P(S\setminus V)\ge1$ require at least two
indices in each of $U$ and $S\setminus V$. Since $V\setminus U$ is
nonempty, $k\ge2+1+2=5$.

\citet[Example~1.10]{Zhou27} exhibited the obstruction in \ref{c:ac}
for $n=1$ and five functions in $L^2$. The next example realizes
the same critical inclusion $U=\{1,2\}\subsetneq V=\{1,2,3\}$ in
every dimension with all pair powers strictly positive. Both sets
pass the tests in Table~\ref{tab:necessary}, but $P(V\setminus U)=2/3$.
Every nonempty set has positive free deficit, so this anchored
increment alone accounts for the failure of boundedness.

\begin{example}\label{ex:five-counterexample}
Let $k=5$, $p_i=3/2$ for all $i$, and
\begin{equation}\label{eq:five-matrix}
 A=\frac{n}{18}
 \begin{pmatrix}
 3&6&3&1&1\\
 6&3&3&1&1\\
 3&3&0&1&1\\
 1&1&1&0&6\\
 1&1&1&6&0
 \end{pmatrix}.
\end{equation}
The exponents $p_i$ and the matrix $A$ satisfy all five necessary conditions in the comparison above.
Moreover, $b(J)>0$ for every nonempty $J$. The only failure of
\ref{c:ac} occurs for $U=\{1,2\}\subsetneq V=\{1,2,3\}$, and
$\Lambda_A$ is unbounded.
\end{example}

\begin{proof}
For $J\subseteq S$, let $r,s,t$ count its labels in
$\{1,2\},\{3\},\{4,5\}$, respectively. Since $L_i=n/3$, summing the
powers in \eqref{eq:five-matrix} gives
\[
 \frac{18}{n}a(J)
 =3\ind_{\{r=1\}}+3\ind_{\{t=1\}}+3s(2-r)+t(3-r-s).
\]
Table~\ref{tab:anchored-subset-deficits} lists these values for every subset $J$.
\begin{table}[htbp]
\caption{Values of $18a(J)/n$ for all subsets $J\subseteq S$}
\label{tab:anchored-subset-deficits}
\begin{tabular*}{0.75\linewidth}{@{\extracolsep{\fill}}crrr@{}}
\toprule
$(r,s)$ & $t=0$ & $t=1$ & $t=2$\\
\midrule
$(0,0)$ & 0 & 6 & 6\\
$(0,1)$ & 6 & 11 & 10\\
$(1,0)$ & 3 & 8 & 7\\
$(1,1)$ & 6 & 10 & 8\\
$(2,0)$ & 0 & 4 & 2\\
$(2,1)$ & 0 & 3 & 0\\
\bottomrule
\end{tabular*}
\end{table}
Since $r,t\in\{0,1,2\}$ and $s\in\{0,1\}$, all four terms are nonnegative.
They vanish simultaneously exactly when
$J$ is $\varnothing$, $U$, $V$, or $S$. Also
$b(J)=a(J)+nr/6>0$ for every nonempty $J$, since each nonempty zero
of $a$ contains $\{1,2\}$. For $|J|\ge2$ this gives
$B(J)<n|J|/3<n(|J|-1)$. Thus homogeneity and all collision and
deficit conditions hold. The reciprocal sums of $U$ and its complement
are $4/3$ and $2$, and for $V$ they occur in reverse order. Both sets
pass the earlier tests, yet $P(V\setminus U)=1/p_3=2/3$.

In the anchored test of Proposition~\ref{prop:increment-necessity}
below, we distribute $f_3^{(N)}$ over $N$ disjoint scales,
giving each piece the same $L^{3/2}$ norm $N^{-2/3}$.
Since
$a(U)=a(V)=0$, the powers of the radii cancel. Summing the $N$
contributions gives
$\Lambda_A(f_1^{(N)},\ldots,f_5^{(N)})\ge cN^{1/3}$ for bounded,
compactly supported nonnegative functions of unit norm, with $c>0$ independent of $N$.
\end{proof}

The next example shows that boundedness can hold when two
successive critical increments both attain the threshold one.

\begin{example}\label{ex:six-endpoint}
Let $k=6$, $p_1=p_2=3/2$, $p_3=\cdots=p_6=2$, and
\begin{equation}\label{eq:six-matrix}
 A=\frac{n}{48}
 \begin{pmatrix}
 0&32&6&6&3&3\\
 32&0&6&6&3&3\\
 6&6&0&24&3&3\\
 6&6&24&0&3&3\\
 3&3&3&3&0&24\\
 3&3&3&3&24&0
 \end{pmatrix}.
\end{equation}
The exponents $p_i$ and the matrix $A$ satisfy all six conditions of
Theorem~\ref{thm:main}, and $\Lambda_A$ is bounded. The nonempty
anchored and free critical sets form the same chain
\[
 U=\{1,2\}\subsetneq V=\{1,2,3,4\}\subsetneq S.
\]
Both \ref{c:ac} and~\ref{c:fc} hold with equality at each of the
two steps, since $P(V\setminus U)=P(S\setminus V)=1$.
\end{example}

\begin{proof}
For $J\subseteq S$, let $r,s,t$ count its labels in
$\{1,2\},\{3,4\},\{5,6\}$, respectively. Since $L_1=L_2=n/3$,
$L_3=\cdots=L_6=n/2$ and all diagonal powers vanish, summing the
powers in \eqref{eq:six-matrix} gives
\[
 \frac{48}{n}a(J)=\frac{48}{n}b(J)
 =16\ind_{\{r=1\}}+12\ind_{\{s=1\}}+12\ind_{\{t=1\}}
   +6s(2-r)+3t(4-r-s).
\]
Table~\ref{tab:six-subset-deficits} lists these values for every subset $J$.
\begin{table}[htbp]
\caption{Values of $48a(J)/n=48b(J)/n$ for all subsets $J\subseteq S$}
\label{tab:six-subset-deficits}
\begin{tabular*}{0.75\linewidth}{@{\extracolsep{\fill}}crrr@{}}
\toprule
$(r,s)$ & $t=0$ & $t=1$ & $t=2$\\
\midrule
$(0,0)$ & 0 & 24 & 24\\
$(0,1)$ & 24 & 45 & 42\\
$(0,2)$ & 24 & 42 & 36\\
$(1,0)$ & 16 & 37 & 34\\
$(1,1)$ & 34 & 52 & 46\\
$(1,2)$ & 28 & 43 & 34\\
$(2,0)$ & 0 & 18 & 12\\
$(2,1)$ & 12 & 27 & 18\\
$(2,2)$ & 0 & 12 & 0\\
\bottomrule
\end{tabular*}
\end{table}
All five terms are nonnegative. They vanish simultaneously exactly
when $J$ is $\varnothing$, $U$, $V$, or $S$. This proves
\ref{c:scale}, \ref{c:anchor} and~\ref{c:free}.

For $|J|\ge2$, we have $P(J)\ge1$, with strict inequality whenever
$b(J)=0$, since each nonempty critical set contains $U$ and
$P(U)=4/3$. Hence
\[
 n(|J|-1)-B(J)=n(P(J)-1)+b(J)>0,
\]
which proves \ref{c:collision}. Finally,
\[
 P(U)=\frac43,\qquad P(V\setminus U)=1,\qquad P(S\setminus V)=1.
\]
For \ref{c:ac}, we consider the chain
$\varnothing\subsetneq U\subsetneq V\subsetneq S$.
For \ref{c:fc}, the chain starts at $U$.
By additivity of $P$, both conditions hold,
with equality precisely for $(U,V)$ and $(V,S)$.
Boundedness follows from Theorem~\ref{thm:main}.
\end{proof}

\subsection{Concentration at the origin and at a nonzero point}

Write $X\asymp Y$ when $cY\leq X\leq CY$ with positive constants
independent of the varying scales. For a real power $\gamma$ the
comparison $c_1t\le d\le c_2t$ gives
\begin{equation}\label{eq:signed-comparison}
 d^{-\gamma}\ge\min\{c_1^{-\gamma},c_2^{-\gamma}\}\,t^{-\gamma}.
\end{equation}
For a measurable set $E$ of finite positive measure the function
$|E|^{-1/p_i}\ind_E$ has norm one in $L^{p_i}$ and integral
$|E|^{1-1/p_i}$. 
When $p_i=\infty$, the normalized function is $\ind_E$.

\begin{proposition}\label{prop:size-necessity}
For each nonempty $J\subseteq S$ and each sufficiently small $\eps>0$,
there exist bounded, compactly supported nonnegative functions $f_i$
with $\norm{f_i}_{p_i}=1$ for every $i\in S$ such that the weighted integral is finite and at least $c\eps^{b(J)}$.
Concentration at the origin gives a second family with lower bound
$c\eps^{a(J)}$. In particular, \eqref{eq:main-bound} forces both deficits
to be nonnegative.
\end{proposition}

\begin{proof}
Fix a unit vector $e\in\R^n$. Write $J=\{j_1,\ldots,j_m\}$ and
$S\setminus J=\{t_1,\ldots,t_{k-m}\}$. For
$0<\eps<(100k)^{-1}$ and $z\in\{0,10e\}$ set
\[
 E_a=\Bball(z+3a\eps e,\eps/4),\qquad
 G_c=\Bball(-(10+10c)e,1/4),
\]
and choose
\[
 f_{j_a}=|E_a|^{-1/p_{j_a}}\ind_{E_a},\qquad
 f_{t_c}=|G_c|^{-1/p_{t_c}}\ind_{G_c}.
\]
Each $f_i$ has $L^{p_i}$ norm one. For each fixed $\eps$, the closed supports
belonging to distinct indices are separated and avoid the origin.
The functions are bounded and compactly supported, and their original
integral is finite.

On this product of supports, every internal distance in $J$ is
comparable to $\eps$. For $z=10e$ the origin distances of its variables
lie in $[9,11]$, and all distances involving exterior points, including
their origin distances, lie between fixed positive bounds.
The kernel is therefore bounded below by $c\eps^{-B(J)}$.
Moreover,
\[
 \int_{E_a}f_{j_a}(x)\,\dd x
 = (\omega_n4^{-n})^{1-1/p_{j_a}}\eps^{L_{j_a}},
\]
while the integrals of the functions indexed by $S\setminus J$ are fixed positive constants.
Consequently,
\begin{equation}\label{eq:free-concentration-test}
 \Lambda_A(f_1,\ldots,f_k)\geq c\eps^{L(J)-B(J)}
 =c\eps^{b(J)},\qquad \norm{f_i}_{p_i}=1.
\end{equation}
For $z=0$ the $J$ variables have origin distances comparable to $\eps$,
so their origin powers supply the additional factor $\eps^{-D(J)}$.
This gives the lower bound $c\eps^{a(J)}$. A uniform bound as
$\eps\downarrow0$ forces $a(J),b(J)\ge0$. 
\end{proof}

\subsection{Nested critical increments}

A single construction gives a quantitative lower bound for all critical
increments. It also applies to the boundary cases of~\ref{c:ac} covered
by rows~(ii) and~(v) above.

\begin{proposition}\label{prop:increment-necessity}
Let $U\subsetneq V\subseteq S$. Suppose that either $a(U)=a(V)=0$,
or $\varnothing\ne U$ and $b(U)=b(V)=0$.
For each such pair there is a constant $c>0$ such that for every integer $N\geq1$ one can
choose bounded, compactly supported nonnegative functions
$f_i^{(N)}$, $i\in S$, with $\norm{f_i^{(N)}}_{p_i}=1$,
such that the multilinear integral is finite and
\begin{equation}\label{eq:increment-test}
  \Lambda_A(f_1^{(N)},\ldots,f_k^{(N)})\geq cN^{1-P(V\setminus U)}.
\end{equation}
Consequently, if \eqref{eq:main-bound} holds, then
$P(V\setminus U)\ge1$ for every nested pair $(U,V)$
satisfying either of the above criticality conditions.
\end{proposition}

\begin{proof}
Write $W=V\setminus U$ and enumerate
\[
 U=\{u_1,\ldots,u_r\},\qquad
 W=\{w_1,\ldots,w_s\},\qquad
 S\setminus V=\{t_1,\ldots,t_{k-r-s}\}.
\]
Here $s\ge1$. If $U=\varnothing$ or $V=S$, the corresponding family
of balls below is empty.
Fix a unit vector $e$, and set
\[
 H=100(k+1),\qquad \rho_m=H^{-m}\ (1\leq m\leq N),
 \qquad \eps=H^{-N-2}.
\]
Use $z=0$ in the anchored case and $z=10e$ in the free case.  Define
\[
 E_a=\Bball(z+3a\eps e,\eps/4),\qquad
 F_{b,m}=\Bball(z+3b\rho_me,\rho_m/4),\qquad
 G_c=\Bball(-(10+10c)e,1/4),
\]
and choose
\begin{align*}
 f_{u_a}&=|E_a|^{-1/p_{u_a}}\ind_{E_a},\\
 f_{w_b}&=N^{-1/p_{w_b}}
       \sum_{m=1}^{N}|F_{b,m}|^{-1/p_{w_b}}\ind_{F_{b,m}},\\
 f_{t_c}&=|G_c|^{-1/p_{t_c}}\ind_{G_c}.
\end{align*}
The distances from $z$ on all the balls
$F_{b,m}$ with a given $m$ belong to
\[
 [(11/4)\rho_m,(3k+1/4)\rho_m].
\]
These intervals are disjoint for distinct $m$, since
$(3k+1/4)/H<11/4$. For $p_{w_b}<\infty$, disjointness gives
\[
 \int f_{w_b}^{p_{w_b}}=N^{-1}\sum_{m=1}^N1=1.
\]
For $p_{w_b}=\infty$, $f_{w_b}$ is the indicator of the union of
its $N$ balls, with essential supremum one. For $i\in U\cup(S\setminus V)$, each $f_i$ is a normalized indicator
function. In particular, if $U=\{i\}$ is free critical, then $p_i=1$
and $\int_{\R^n} f_i(x)\dd x=1$ for every $\eps$.

Let $\Omega_m$ be the product region where each $U$ variable lies in
its $E_a$, every $W$ variable uses its ball $F_{b,m}$ at the same
scale, and the exterior variables lie in their $G_c$.  Since
$W\ne\varnothing$, these regions are disjoint.  On $\Omega_m$,
internal $U$ distances are comparable to $\eps$, internal $W$
distances are comparable to $\rho_m$, and all $U$--$W$ distances are
comparable to $\rho_m$.  More explicitly, the last distances lie
between $2\rho_m$ and $(3k+1)\rho_m$, because
$\eps/\rho_m\leq H^{-2}$.  Every cluster point has distance less
than one from $z$.  All distances involving exterior points, and all
their origin distances, remain between fixed positive bounds.

In the anchored case the $U$ and $W$ origin distances are comparable
to $\eps$ and $\rho_m$, respectively.  Applying
\eqref{eq:signed-comparison} to every factor of the original kernel
gives the lower bound
\[
 c\eps^{-D(U)-B(U)}
 \rho_m^{-[D(V)-D(U)+B(V)-B(U)]}.
\]
In the free case every cluster origin distance is in $[9,11]$, and
the corresponding kernel lower bound is
\[
 c\eps^{-B(U)}\rho_m^{-[B(V)-B(U)]}.
\]
For either choice of $z$, the integral of
$\prod_{i\in S}f_i(x_i)$ over $\Omega_m$ equals
a fixed positive constant times
\[
 N^{-P(W)}\eps^{L(U)}\rho_m^{L(W)}.
\]
Thus the contribution of $\Omega_m$ to the original integral is at
least
\[
 \begin{cases}
 cN^{-P(W)}\eps^{a(U)}\rho_m^{a(V)-a(U)},&z=0,\\
 cN^{-P(W)}\eps^{b(U)}\rho_m^{b(V)-b(U)},&z=10e.
 \end{cases}
\]
In either case, both exponents of the scale parameters are zero. Hence each $\Omega_m$ contributes at least
$cN^{-P(W)}$.
Summing
over $m=1,\ldots,N$ proves \eqref{eq:increment-test}.

The full integral is finite for each $N$, even where the variables in
$W$ use different scales. Indeed, the closed balls at different $W$ scales are separated by
the radial intervals above.  At one scale, balls belonging to
distinct $W$ indices have centers at least $3\rho_m$ apart and
radii summing to $\rho_m/2$.  The $U$ balls are likewise mutually
separated and are separated from every $W$ ball by the preceding
$U$--$W$ comparison.  The exterior balls are mutually separated and
separated from the cluster.  All balls avoid the origin.  There
are finitely many balls for a fixed $N$, so the original kernel
is bounded on the entire product of the closed supports.

Since $\norm{f_i}_{p_i}=1$ for every $i$, boundedness of the form gives
$C\geq cN^{1-P(W)}$ for every $N$, which forces $P(W)\geq1$.
\end{proof}

Proposition~\ref{prop:size-necessity} gives
\ref{c:anchor} and~\ref{c:free}.
Proposition~\ref{prop:increment-necessity} gives
\ref{c:ac} and~\ref{c:fc}.
Items~(i) and~(iv) of \citet[Theorem~3.1]{ZDWY22}
give \ref{c:scale} and~\ref{c:collision}, respectively.
This completes the proof of necessity.

\section{Geometry and estimates on strict merge cells}
\label{sec:strict}

On a strict merge cell the free deficit is positive at every proper
internal node, while the root deficit may vanish. We prove a cell
estimate for $1<p_i\le\infty$. If $p_i=1$, the singleton $\{i\}$ is free critical and is treated
in Section~\ref{sec:critical}.
Only the off-diagonal powers occur in this section.

For $0<h<n$, we normalize the Riesz potential by
\[
 \mathcal P_h F(x)=\int_{\R^n}\abs{x-y}^{-h}F(y)\dd y.
\]
For nonnegative measurable $F$, the integral is understood in the
extended sense. The strong-type Hardy--Littlewood--Sobolev (HLS)
inequality \citep[Chapter~V]{Stein70} (see also Lemma~4.1, (4.15),
in the preprint version of \citet{DaiLiuQin21}) states that, if $1<p<\infty$
and $n/p'<h<n$, 
then
\begin{equation}\label{eq:strict-potential-bound}
 \norm{\mathcal P_h F}_q\le C\norm{F}_p,
 \qquad
 \frac1q=\frac1p+\frac hn-1=\frac hn-\frac1{p'}.
\end{equation}
Here $1<p<q<\infty$, and the constant depends only on $n,p,h$. 
The following consequence of the HLS inequality gives the local two-function
estimate we use at the root of a merge tree.

\begin{lemma}
	\label{lem:local-bilinear}
	Let \(1<u,v<\infty\). Suppose that
	\begin{equation}\label{eq:strict-pair-hypotheses}
		\lambda<n,\qquad \lambda\le\frac{n}{u'}+\frac{n}{v'},
	\end{equation}
	where \(\lambda\) may be negative. If \(F\in L^u(\R^n)\) and
	\(G\in L^v(\R^n)\) are supported in $E=\Bball(z,R)$, then
	\begin{equation}\label{eq:strict-pair-bound}
		\int_{\R^n\times\R^n}
		\frac{\abs{F(x)}\abs{G(y)}}{\abs{x-y}^{\lambda}}\dd x\dd y
		\le C R^{\frac{n}{u'}+\frac{n}{v'}-\lambda}\norm{F}_u\norm{G}_v.
	\end{equation}
	When \(\lambda=n/u'+n/v'\), the same bound holds for all
    \(F\in L^u(\R^n)\) and \(G\in L^v(\R^n)\), with no support restriction. The constant depends only on \(n,u,v,\lambda\).
\end{lemma}

\begin{proof}
	Take \(F,G\ge0\). If \(\lambda=\frac{n}{u'}+\frac{n}{v'}<n\), then
	\(\frac1u+\frac1v+\frac{\lambda}{n}=2\). Since \(\lambda>0\), the bilinear form of the
	strong-type HLS inequality directly yields
	\[
	\int_{\R^n\times\R^n}
	\frac{F(x)G(y)}{\abs{x-y}^{\lambda}}\dd x\dd y
	\le C \norm{F}_u\norm{G}_v.
	\]
	This is \eqref{eq:strict-pair-bound} with radius power zero.
	
	If \(\lambda<\frac{n}{u'}+\frac{n}{v'}\), choose
	\begin{equation}\label{eq:strict-pair-choice}
		\max\left\{\lambda,\frac{n}{u'},\frac{n}{v'}\right\}<h<\min\left\{n,\frac{n}{u'}+\frac{n}{v'}\right\}.
	\end{equation}
	This interval is nonempty. By \eqref{eq:strict-pair-hypotheses}
	and the strict inequality in this case, $\lambda$ is less than
	both $n$ and $n/u'+n/v'$. The same is true of $n/u'$ and
	$n/v'$, since both lie in $(0,n)$.
	Set \(d=\frac{n}{u'}+\frac{n}{v'}-h\). Then
	\(0<d<\min\{\frac{n}{u'},\frac{n}{v'}\}<n\). On \(E\times E\),
	\[
	\abs{x-y}^{-\lambda}\le(2R)^{h-\lambda}\abs{x-y}^{-h}.
	\]
	Since \(\frac{n}{v'}<h<n\), estimate~\eqref{eq:strict-potential-bound}
	applied to \(\mathcal P_h G\) gives
	\(\norm{\mathcal P_h G}_q\le C\norm{G}_v\), where
	\(1/q=h/n-1/v'\). The positive numbers \(1/u\), \(1/q\), and \(d/n\)
	sum to one. H\"older's inequality, now including the characteristic
	function of \(E\), yields
	\[
	\int_E F\mathcal P_h G
	\le\norm{F}_u\norm{\mathcal P_h G}_q\norm{\ind_E}_{n/d}
	\le C R^d\norm{F}_u\norm{G}_v.
	\]
	Multiplication by \((2R)^{h-\lambda}\) proves
	\eqref{eq:strict-pair-bound}, also for negative \(\lambda\).
\end{proof}

\subsection{A finite decomposition by merge trees}

Let $\abs I=m\ge2$ and $y_I\in\mathcal X_I$. Following
\citet[Construction~A, p.~49]{Kruskal56}, process the edges of the
complete graph on $I$ in nondecreasing order of length, breaking
ties by a fixed order on labelled pairs. Accept an edge exactly
when it joins two distinct components of the current forest.
A \emph{merge cell} consists of all configurations with the same
ordered list of accepted edges.
\begin{lemma}[Kruskal cells]\label{lem:kruskal}
	The merge cells form a finite Borel partition of $\mathcal X_I$.
	On each cell the merge tree and the order of mergers are fixed.
	The accepted edges form a minimum spanning tree $\mathcal T$.
	For distinct $i,j\in I$, let $u_{ij}$ be the largest edge length
	on the path from $i$ to $j$ in $\mathcal T$. Then
	\begin{equation}\label{eq:kruskal-comparison}
		u_{ij}\le\abs{y_i-y_j}\le(m-1)u_{ij}.
	\end{equation}
	The last edge accepted on this path has length $u_{ij}$ and
	marks the first merger connecting $i$ and $j$.
	These conclusions remain valid with one point fixed, in particular
	for $y_I=(0,x_S)$ with $x_S\in\mathcal X_S^0$.
\end{lemma}
\begin{proof}
	The ordered list of accepted edges is a finite-valued Borel
	function of $y_I$, since it depends only on finitely many
	comparisons of continuous distance functions. It determines all
	successive mergers, whose lengths are nondecreasing towards the
	root.
	
	By \citet{Kruskal56}, the accepted edges form a minimum spanning
	tree. At each stage the accepted forest is a subgraph of
	$\mathcal T$, so $i$ and $j$ become connected precisely when the
	last edge of their path is accepted. By the order of acceptance,
	this edge has length $u_{ij}$. This merger occurs no later than
	the step at which $\{i,j\}$ is processed, giving
	$u_{ij}\le\abs{y_i-y_j}$. The other inequality follows from the
	triangle inequality along at most $m-1$ edges.
\end{proof}

\subsection{Separated trees and integration with one coordinate fixed}

To treat infinite exponents, we will contract a proper subtree whose
leaves all have $p_i=\infty$ and adjust the power at its parent.
We therefore allow an independent real power at each internal node.

\begin{definition}\label{def:diameter-tree}
Let $T$ be a rooted full binary tree on a leaf set $I\subseteq S$,
$\abs I\ge2$. Identify each node with its set of leaves. Write $\mathcal I(T)$ for its internal nodes, including $I$.
Assign $\kappa_v\in\mathbb R$ to each internal node and set
\[
B_T(v)=\sum_{\substack{w\in\mathcal I(T)\\w\subseteq v}}\kappa_w,
\quad b_T(v)=L(v)-B_T(v),
\quad \delta_T(v)=n(\abs v-1)-B_T(v).
\]
For $x_I\in\mathcal X_I$, let
$d_{v}=\max_{i,j\in v}\abs{x_i-x_j}$ for internal $v$.
For $M\ge1$, let $\mathcal G_T(M)$ consist of configurations
for which, at every internal node $v$ with children $v_1,v_2$,
every pair $(i,j)\in v_1\times v_2$ satisfies
$\abs{x_i-x_j}\ge d_v/M$.
On this region put $W_T(x)=\prod_{v\in\mathcal I(T)}d_{v}^{-\kappa_v}$.
\end{definition}

The separation condition compares every distance between the two children
with the diameter of their parent. This permits estimates with powers of
either sign. To integrate over a subtree whose leaves all have $p_i=\infty$,
we need the following estimate with one coordinate fixed.

\begin{lemma}\label{lem:trees-pinned-integral}
Let $n\ge1$, let $T$ be a rooted full binary tree on
$I\subseteq S$ with $\abs I\ge2$, and let its node powers be real.
Assume $\delta_T(v)>0$ for every internal node, and fix $M\ge1$ and $i_0\in I$.
Then there is a finite $C$, depending only on the tree and the parameters specified above, such that for
every $z\in\R^n$ and $H>0$,
\[
\left.
\int_{\{x\in\mathcal G_T(M):\,d_{I}\le H\}}
W_T(x)\prod_{i\in I\setminus\{i_0\}}\dd x_i
\right|_{x_{i_0}=z}
\le C H^{\delta_T(I)}.
\]
\end{lemma}

\begin{proof}
We use differences of representative coordinates and integrate
their lengths from the leaves of $T$ towards its root.
	
Choose a representative leaf $\operatorname{rep}(v)$ in every node, retaining one child's
representative at each merger and arranging $\operatorname{rep}(I)=i_0$.
For each internal node $v$, join the representatives of its two children.
Each merger joins two disjoint trees by one edge, so these edges
form an auxiliary tree with vertex set $I$. We root this auxiliary
tree at $i_0$ and orient its edges away from $i_0$. The resulting edge
differences $y_v$, together with $x_{i_0}$, are coordinates with
absolute Jacobian one. Indeed, in the auxiliary tree we recover
the coordinate of each vertex other than $i_0$ by adding the
corresponding edge difference to its parent's coordinate. Ordering
the vertices so that each parent precedes its children makes this
a triangular substitution with diagonal entries one.
Write $r_v=\abs{y_v}$. On the domain of integration,
\[
r_v\le d_{v}\le M r_v,
\qquad r_w\le M r_v
\quad\text{if $w$ is an internal child of $v$},
\qquad r_I\le H.
\]
Thus $W_T\le C\prod_v r_v^{-\kappa_v}$, also for negative powers.

Having estimated the weight, we retain only the restrictions
\[
0<r_I\le H,\qquad 0<r_w\le Mr_v
\]
for every internal child $w$ of $v$.
The angular variables are now unrestricted, so we may use
polar coordinates in each edge variable.
Let $\sigma_{n-1}$ be the surface measure of the unit sphere
in $\R^n$ (so $\sigma_0=2$). The enlarged integral over a subtree $v$
with its top edge length at most $t$ is denoted by $J_v(t)$. Set
$J_{\{i\}}(t)=1$. Tonelli's theorem gives
\[
J_v(t)=\sigma_{n-1}\int_0^t
r^{n-1-\kappa_v}J_{v_1}(Mr)J_{v_2}(Mr)\dd r.
\]
The identity
\[
\delta_T(v)=n-\kappa_v+
\sum_{\substack{w\text{ child of }v\\w\in\mathcal I(T)}}\delta_T(w)
\]
shows inductively that $J_v(t)=C_v t^{\delta_T(v)}$ at every internal node, since
the integrand has power $\delta_T(v)-1>-1$.
Taking $v=I$ proves the bound.
\end{proof}

\subsection{Choice of Lebesgue exponents}

\begin{lemma}\label{lem:allocation}
Let $T$ be a tree as in Definition~\ref{def:diameter-tree}, with
$1<p_i\le\infty$ at each leaf. Assume $\delta_T(v)>0$ for all internal
nodes, $b_T(v)>0$ for proper internal nodes, and $b_T(I)\ge0$. Suppose
that every internal node contains a leaf of finite exponent and that
the two children $A_1,A_2$ of the root satisfy
$P(A_1)>0$ and $P(A_2)>0$.
Set $\ell_{\{i\}}=L_i$. There are $\ell_v\in(0,n)$ at all proper
internal nodes such that, after ordering their children by
$\ell_{v_1}\ge\ell_{v_2}$,
\begin{equation}\label{eq:allocation-interval}
 \max\{0,\ell_{v_1}+\ell_{v_2}-n\}<\ell_v
 <\min\{\ell_{v_1},b_T(v),n\}.
\end{equation}
Both $\ell_{A_1}$ and $\ell_{A_2}$ lie in $(0,n)$,
and the choices can be made so that
\begin{equation}\label{eq:allocation-root-exponent}
 \lambda:=\ell_{A_1}+\ell_{A_2}-b_T(I)<n.
\end{equation}
\end{lemma}

\begin{proof}
Put $Q_v=\max\{0,n(1-P(v))\}$. At a leaf,
$Q_{\{i\}}=L_i=n(1-1/p_i)\in(0,n]$. For children $v_1,v_2$,
\begin{equation}\label{eq:allocation-threshold-recursion}
Q_v=\max\{0,Q_{v_1}+Q_{v_2}-n\}.
\end{equation}
If $P(v_1)<1$ and $P(v_2)<1$, substitution gives
\eqref{eq:allocation-threshold-recursion}.
Otherwise, by symmetry, suppose $P(v_1)\ge1$.
Then $Q_v=Q_{v_1}=0$ and $Q_{v_2}\le n$,
so both sides of \eqref{eq:allocation-threshold-recursion}
vanish. Every internal node has $Q_v<n$. At a proper
internal node we have $b_T(v)>Q_v$ by the strict deficit
hypothesis when $P(v)\ge1$, and otherwise it follows from
\[
b_T(v)-n(1-P(v))=\delta_T(v)>0.
\]

We construct admissible assignments in each proper subtree whose top
value approaches $Q_v$ from above at an internal node. A leaf has its
fixed value. Choose
admissible assignments in the two child subtrees with their top values
approaching $Q_{v_1},Q_{v_2}$. Put
$\tau=\max\{0,\ell_{v_1}+\ell_{v_2}-n\}$. By
\eqref{eq:allocation-threshold-recursion}, $\tau\ge Q_v$ and $\tau$
approaches $Q_v$. Both child values are positive and at most $n$,
and at least one is below $n$. Indeed, an internal child has value
strictly below $n$, and a leaf has value $n$ only if its exponent
is infinite. If both children were leaves of infinite exponent, we
would have $P(v)=0$, contrary to the hypothesis on $v$.
It follows that
\[
\tau<\max\{\ell_{v_1},\ell_{v_2}\},\qquad \tau<n.
\]
For sufficiently close child choices, $\tau<b_T(v)$ as well.
We may therefore choose $\ell_v$ above $\tau$ and below all three
upper bounds in \eqref{eq:allocation-interval}, with
$\ell_v-\tau$ arbitrarily small. This proves the induction.

It remains to verify the root constraint.
If $P(A_1)<1$ and $P(A_2)<1$, then
\[
Q_{A_1}+Q_{A_2}-b_T(I)
=B_T(I)-n(\abs I-2)<n
\]
by $\delta_T(I)>0$.
Otherwise, by symmetry, suppose $P(A_1)\ge1$.
Then $Q_{A_1}=0$, while $P(A_2)>0$ gives $Q_{A_2}<n$.
Since $b_T(I)\ge0$, we again have
\[
Q_{A_1}+Q_{A_2}-b_T(I)<n.
\]
Taking the child assignments sufficiently close to
their thresholds gives \eqref{eq:allocation-root-exponent}.
Each $\ell_{A_j}$ lies in $(0,n)$ by construction
if $A_j$ is internal and by the finite exponent of
its leaf otherwise.
\end{proof}

\subsection{Strict estimates and contraction of infinite-exponent subtrees}

\begin{theorem}\label{thm:diameter-tree}
Let $n\ge1$, let $T$ have leaf set $I\subseteq S$ with $\abs I\ge2$, let its node powers be
real, and let $1<p_i\le\infty$ at every leaf. Suppose
$\delta_T(v)>0$ for every internal node, $b_T(v)>0$ for every proper
internal node, and $b_T(I)\ge0$. For each $M\ge1$ there is a finite
constant depending only on the tree, the fixed parameters, and $M$ such that, for every
ball $\Bball(z,R)$ and all nonnegative functions $f_i\in L^{p_i}(\R^n)$
supported there,
\[
\int_{\mathcal G_T(M)}W_T(x)\prod_{i\in I}f_i(x_i)\prod_{i\in I}\dd x_i
\le C R^{b_T(I)}\prod_{i\in I}\norm{f_i}_{p_i}.
\]
If $b_T(I)=0$, the estimate holds on arbitrary supports with radius factor one.
\end{theorem}

\begin{proof}
Let \(A_1,A_2\) be the children of the root \(I\). A node \(v\)
contains a finite-exponent leaf if and only if \(P(v)>0\).
We distinguish three cases according to the distribution of these
leaves.
We first ask whether some proper internal node \(U\) satisfies
\(P(U)=0\). If so, we are in Case~2, even if an infinite-exponent
leaf is also attached directly to the root.
Otherwise, every proper internal node has positive reciprocal sum.
In particular, this holds for each child of the root that is itself
an internal node. Thus only those children of the root that are
leaves, if any, remain to be checked.
If neither child is an infinite-exponent leaf, then
\(P(A_1)>0\) and \(P(A_2)>0\), whence
\(P(I)=P(A_1)+P(A_2)>0\).
Thus every internal node and both children of the root have
positive reciprocal sums. This is Case~1.
If at least one child of the root is an infinite-exponent leaf,
we are in Case~3. The three cases are therefore mutually
exclusive and exhaustive.

The first case admits a direct estimate along representative edges.
If $b_T(I)>0$, replacing the infinite exponents by a large finite
$q$ on the given ball reduces the other two cases to the first.
If $b_T(I)=0$, we instead argue by induction on $\abs I$, contracting
$U$ in the second case and integrating out the infinite-exponent
leaf attached directly to the root in the third.

In the first case, we use the parameters and child order of
Lemma~\ref{lem:allocation} to redistribute the powers $\kappa_v$. Set
$h_v=\ell_{v_1}+\ell_{v_2}-\ell_v$ at each proper internal node and
$h_I=\lambda$ at the root.
At every proper internal node $v$, the allocation gives
\begin{equation}\label{eq:strict-assigned-power-range}
	0<\ell_{v_2}<h_v<n.
\end{equation}
Set $e_v=b_T(v)-\ell_v>0$ at such nodes and
$e_v=0$ at the root and leaves.
The assigned powers sum to $L(v)-\ell_v$ over the internal nodes
below and including a proper node $v$, since intermediate $\ell$-terms
cancel. At the root they sum to $L(I)-b_T(I)=B_T(I)$. Subtracting the
cumulative sums of the original powers, and then those for the two
children, gives $h_v-\kappa_v=e_v-e_{v_1}-e_{v_2}$.
Consequently, writing $\operatorname{par}(v)$ for the parent of $v$,
\begin{equation}\label{eq:strict-transfer-identity}
\prod_{v\in\mathcal I(T)}d_{v}^{h_v-\kappa_v}
=\prod_{\substack{v\in\mathcal I(T)\\v\ne I}}
\left(\frac{d_{v}}{d_{\operatorname{par}(v)}}\right)^{e_v}
\le1.
\end{equation}
The inequality uses only the increase of diameters under inclusion.

To integrate from the leaves toward the root, we retain one representative coordinate for each proper subtree. At a leaf let $\operatorname{rep}(\{i\})=i$. At a proper internal node retain
$\operatorname{rep}(v)=\operatorname{rep}(v_1)$, with the child order in \eqref{eq:allocation-interval}.
For every internal node set
$r_v=\abs{x_{\operatorname{rep}(v_1)}-x_{\operatorname{rep}(v_2)}}$, using $A_1,A_2$ at the root.
On $\mathcal G_T(M)$ we have $d_{v}/M\le r_v\le d_{v}$.
Together with \eqref{eq:strict-transfer-identity}, this gives
\begin{equation}\label{eq:strict-representative-majorant}
W_T(x)\le C\prod_{v\in\mathcal I(T)}r_v^{-h_v}.
\end{equation}
We have $h_v>0$ at every proper internal node $v$. If $h_I<0$,
the root comparison uses $d_{I}\le M r_I$. Thus
\eqref{eq:strict-representative-majorant}
also covers that sign. 
By nonnegativity, we may now integrate the majorant
over $(\R^n)^I$.

At a leaf set $F_{\{i\}}=f_i$ and $t_{\{i\}}=p_i$.
For a proper internal node let
\[
t_v=\frac{n}{n-\ell_v},\qquad
F_v(x)=F_{v_1}(x)\mathcal P_{h_v}F_{v_2}(x).
\]
With $j=\operatorname{rep}(v)$, Tonelli's theorem gives
\begin{equation}\label{eq:strict-node-integral}
 F_v(x)=\left.
 \int_{(\R^n)^{v\setminus\{j\}}}
 \prod_{i\in v} f_i(x_i)
 \prod_{\substack{w\in\mathcal I(T)\\ w\subseteq v}}r_w^{-h_w}
 \dd x_{v\setminus\{j\}}\right|_{x_j=x}
\end{equation}
for almost every retained coordinate $x$.
Indeed, the two child leaf sets are disjoint, and their connecting edge
involves only their representative coordinates. This proves the identity
inductively. In particular, $\supp F_v\subseteq\supp f_j$ for $j=\operatorname{rep}(v)$.

By \eqref{eq:strict-assigned-power-range}, $1<t_{v_2}<\infty$ and
$\ell_{v_2}<h_v<n$. The strong HLS estimate~\eqref{eq:strict-potential-bound}
therefore gives a bounded map $\mathcal P_{h_v}\colon L^{t_{v_2}}(\R^n)
\to L^{q_v}(\R^n)$ with $1<t_{v_2}<q_v<\infty$ and
\[
\frac1{q_v}=\frac{h_v-\ell_{v_2}}n
=\frac{\ell_{v_1}-\ell_v}n>0,
\qquad
\frac1{t_{v_1}}+\frac1{q_v}=\frac1{t_v}.
\]
Applying H\"older's inequality to
$F_{v_1}\mathcal P_{h_v}F_{v_2}$, also when $t_{v_1}=\infty$, gives by induction
\begin{equation}\label{eq:strict-node-norm}
\norm{F_v}_{t_v}\le C\prod_{i\in v}\norm{f_i}_{p_i}.
\end{equation}
Products with a zero factor are taken to be zero. The norm bounds
permit finite representatives almost everywhere. Changes on null sets
do not affect the integrals.

At the root the enlarged integral is
\[
\int_{\R^n}\int_{\R^n}
F_{A_1}(x)F_{A_2}(y)\abs{x-y}^{-\lambda}\dd y\dd x.
\]
The exponents $t_{A_1}$ and $t_{A_2}$ both lie in $(1,\infty)$.
Moreover \eqref{eq:allocation-root-exponent} gives $\lambda<n$, and
$\lambda\le\ell_{A_1}+\ell_{A_2}$ because $b_T(I)\ge0$.
Lemma~\ref{lem:local-bilinear} and \eqref{eq:strict-node-norm}
give the desired radius power $\ell_{A_1}+\ell_{A_2}-\lambda=b_T(I)$
and, when $b_T(I)=0$, the bound on arbitrary supports.

For the second and third cases with $b_T(I)>0$, replace each
infinite exponent by a common $q\in(1,\infty)$. If $m_v$ counts
the replacements in $v$, the new deficit is
\[
b_T^{(q)}(v)=b_T(v)-\frac{nm_v}{q}.
\]
Since the finitely many internal nodes all have positive deficits,
we can choose $q$ large enough to keep them positive. The collision
margins are unchanged. Every node now has positive reciprocal sum,
so the first case applies. For $p_i=\infty$ the support condition gives
\[
\norm{f_i}_q\le\abs{\Bball(z,R)}^{1/q}\norm{f_i}_\infty.
\]
With $m=m_I$, the radius factors combine as
$R^{b_T(I)-nm/q}R^{nm/q}=R^{b_T(I)}$.

When $b_T(I)=0$, this replacement would give $b_T^{(q)}(I)<0$ in
Cases~2 and~3. We argue by strong induction on $s=\abs I\ge2$.
Write $\mathcal J_T(f)$ for the integral in the theorem. We claim
that $\mathcal J_T(f)\le C\prod_{i\in I}\norm{f_i}_{p_i}$ for
arbitrary supports, for every tree with $s$ leaves and all leaf
exponents and real node powers satisfying the hypotheses of the
theorem with $b_T(I)=0$. For any such tree, $\delta_T(I)>0$ and
the identity
\begin{equation}\label{eq:trees-critical-reciprocals}
\delta_T(I)=b_T(I)+n(P(I)-1)
\end{equation}
imply $P(I)>1$. Since each $1/p_i<1$, at least two leaves have
finite exponents. For $s=2$ these are the two children of the root,
so Case~1 proves the claim.


Fix $s\ge3$ and assume the claim for all trees with
$t$ leaves, $2\le t<s$, and all admissible node powers.
We have already proved the estimate in Case~1 for every $s$,
so only Cases~2 and~3 remain.

In Case~2, choose a proper internal node $U$ with $P(U)=0$.
Then $p_i=\infty$ for every $i\in U$. We contract $U$ by integrating
out all but one of its coordinates and absorbing the resulting factor
into the weight at its parent $V$.
Choose $i_0\in U$ and let $D=U\setminus\{i_0\}$ be the set of labels
to be removed. Replacing the subtree $T_U$ rooted at $U$ by the single
leaf $i_0$, with $p_{i_0}=\infty$, gives a tree $T'$ on $I'=I\setminus D$.
Each internal node $v$ outside $T_U$ corresponds to the internal node
$v'=v\setminus D$ of $T'$. Write $d'_{v'}$ for its diameter.

Consider the projection $\pi(x_I)=x_{I'}$ and take
$x_I\in\mathcal G_T(M)$. At each strict ancestor $v$ of $U$, the
child containing $U$ retains $i_0$, while the other child retains all
its leaves. Thus we can choose retained labels $i,j$ in different
children of $v$. For every such pair, separation gives
$d_v/M\le\abs{x_i-x_j}\le d'_{v'}$. Since deleting points cannot
increase the diameter, we obtain
\begin{equation}\label{eq:trees-projected-diameters}
d'_{v'}\le d_v\le Md'_{v'}.
\end{equation}
Moreover, every such pair satisfies
$\abs{x_i-x_j}\ge d_v/M\ge d'_{v'}/M$. Nodes disjoint from $U$
are unchanged. Hence $\pi(\mathcal G_T(M))\subseteq\mathcal G_{T'}(M)$.

For each $x_{I'}\in(\R^n)^{I'}$, define the fibre
\[
 \mathcal F(x_{I'})=
 \{x_D\in(\R^n)^D:(x_{I'},x_D)\in\mathcal G_T(M)\}.
\]
It is nonempty precisely when $x_{I'}\in\pi(\mathcal G_T(M))$.
Fix such an $x_{I'}$ and write $\mathcal R=\mathcal I(T)\setminus\mathcal I(T_U)$
for the surviving internal nodes. On the fibre, \eqref{eq:trees-projected-diameters} gives
\[
 d_v^{-\kappa_v}\le M^{\abs{\kappa_v}}(d'_{v'})^{-\kappa_v}
 \qquad(v\in\mathcal R)
\]
for either sign of $\kappa_v$. These upper bounds depend only on
$x_{I'}$, so they can be taken outside the integral in $x_D$.

For $x_D$ in the fibre, $x_U=(x_{i_0},x_D)$ satisfies the separation
conditions within $U$, and \eqref{eq:trees-projected-diameters} at $V$
gives $d_U\le d_V\le Md'_{V'}$. Thus, with $H=Md'_{V'}$,
\[
 \mathcal F(x_{I'})\subseteq
 \{x_D:(x_{i_0},x_D)\in\mathcal G_{T_U}(M),\ d_U\le H\}.
\]
The retained coordinates determine both $x_{i_0}$ and $H$.
Since $T_U$ inherits the positive collision margins of $T$, we may
enlarge the fibre to the set on the right and apply
Lemma~\ref{lem:trees-pinned-integral} with $x_{i_0}$ fixed. This gives
\[
 \int_{\mathcal F(x_{I'})} W_{T_U}(x_U)\dd x_D
 \le C H^{\delta_T(U)}\le C(d'_{V'})^{\delta_T(U)}.
\]

To absorb $(d'_{V'})^{\delta_T(U)}$ into the parent weight $(d'_{V'})^{-\kappa_V}$, set
\[
 \kappa'_{V'}=\kappa_V-\delta_T(U),\qquad
 \kappa'_{v'}=\kappa_v\quad(v\in\mathcal R,\ v\ne V).
\]
Combining the two estimates now gives
\[
 \int_{\mathcal F(x_{I'})} W_T(x_I)\dd x_D
 \le C(d'_{V'})^{\delta_T(U)}
 \prod_{v\in\mathcal R}(d'_{v'})^{-\kappa_v}
 = C W_{T'}(x_{I'}).
\]

We bound $f_i$ by $\norm{f_i}_\infty$ for every $i\in U$.
This removes the factor $f_{i_0}(x_{i_0})$, but $x_{i_0}$ remains
a variable of integration. We therefore set $f'_{i_0}\equiv1$ and
$f'_i=f_i$ for $i\in I\setminus U$. Integrating first in $x_D$ by
Tonelli's theorem and using the fibre estimate, we obtain
\[
 \mathcal J_T(f)\le
 C\Bigl(\prod_{i\in U}\norm{f_i}_\infty\Bigr)\mathcal J_{T'}(f').
\]

To apply the induction hypothesis, put $d=\abs D=\abs U-1$.
For every strict ancestor $v$ of $U$, the sum defining $B_T(v)$
includes all the powers in $T_U$ as well as the power at $V$.
The contraction removes the powers in $T_U$ and decreases
$\kappa_V$ by $\delta_T(U)$. Hence
\[
B_{T'}(v')=B_T(v)-B_T(U)-\delta_T(U)=B_T(v)-nd.
\]
Here we used $B_T(U)+\delta_T(U)=nd$. Each removed leaf has
$L_i=n$, so $L(v')=L(v)-nd$.
Since $\abs{v'}=\abs v-d$, it follows that
\[
 b_{T'}(v')=b_T(v),\qquad \delta_{T'}(v')=\delta_T(v).
\]
Nodes disjoint from $U$ are unchanged. Thus $T'$ satisfies all the
hypotheses, with $b_{T'}(I')=0$. All finite-exponent leaves remain,
so $2\le\abs{I'}<\abs I$. Since the induction hypothesis allows arbitrary
supports and $\norm{f'_{i_0}}_\infty=1$, applying it to
$\mathcal J_{T'}(f')$ yields
\[
 \mathcal J_T(f)
 \le C\Bigl(\prod_{i\in U}\norm{f_i}_\infty\Bigr)
       \prod_{i\in I\setminus U}\norm{f_i}_{p_i}
 = C\prod_{i\in I}\norm{f_i}_{p_i}.
\]

Finally, in Case~3, \eqref{eq:trees-critical-reciprocals}
gives $P(I)>1$, so exactly one child of the root has reciprocal sum
zero. It is a leaf $\{i_0\}$ with $p_{i_0}=\infty$. The other child
$U=I\setminus\{i_0\}$ satisfies $P(U)=P(I)>1$. Since $1/p_i<1$ for all $i$, we have
$\abs U\ge2$. Thus $U$ is a proper internal node and $b_T(U)>0$.
The singleton contributes $n$ to $L(I)$ and nothing to $B_T(I)$.
Using $B_T(I)=L(I)$, we obtain
\[
 \kappa_I=B_T(I)-B_T(U)=n+L(U)-B_T(U)=n+b_T(U).
\]

We integrate first in $y=x_{i_0}$. All separation conditions below
the root involve only $x_U$, so the projection of $\mathcal G_T(M)$
onto these coordinates lies in $\mathcal G_{T_U}(M)$, where $T_U$
is the subtree rooted at $U$. For fixed $x_U\in\mathcal G_{T_U}(M)$,
let $\mathcal A(x_U)=\{y\in\R^n:(y,x_U)\in\mathcal G_T(M)\}$.
On this fibre the weight factors as
$W_T(y,x_U)=d_I^{-n-b_T(U)}W_{T_U}(x_U)$.
Choose $j\in U$ and put $r=\abs{y-x_j}$. Since $i_0$ and $j$ lie
in different children of the root, separation gives
\[
 0<d_U/M\le d_I/M\le r\le d_I.
\]
Here $d_U>0$ since $\abs U\ge2$ and the points in $x_U$ are distinct.
The upper bound on $r$ gives $d_I^{-n-b_T(U)}\le r^{-n-b_T(U)}$,
while the lower bound places the fibre in the complement of $\Bball(x_j,d_U/M)$. In polar coordinates about $x_j$ we obtain
\begin{align*}
 \int_{\mathcal A(x_U)}d_I^{-\kappa_I}f_{i_0}(y)\dd y
 &\le \norm{f_{i_0}}_\infty
 \int_{\abs{y-x_j}\ge d_U/M}\abs{y-x_j}^{-n-b_T(U)}\dd y\\
 &=\sigma_{n-1}\norm{f_{i_0}}_\infty
   \int_{d_U/M}^{\infty}r^{-1-b_T(U)}\dd r\\
 &=\frac{\sigma_{n-1}M^{b_T(U)}}{b_T(U)}
   \norm{f_{i_0}}_\infty d_U^{-b_T(U)}.
\end{align*}
Here $d_U/M$ is a fixed positive lower limit, and $b_T(U)>0$ ensures
convergence at infinity.

To absorb $d_U^{-b_T(U)}$, let $\widehat T$ be $T_U$ with the root
power increased from $\kappa_U$ to $\kappa_U+b_T(U)$. This leaves the
separated region unchanged and gives
$W_{\widehat T}(x_U)=d_U^{-b_T(U)}W_{T_U}(x_U)$. Thus Tonelli's theorem
and the fibre estimate yield
\[
 \mathcal J_T(f)\le C\norm{f_{i_0}}_\infty
 \int_{\mathcal G_{\widehat T}(M)}
 W_{\widehat T}(x_U)\prod_{i\in U}f_i(x_i)\dd x_U.
\]
Every proper internal node of $\widehat T$ retains its positive
free deficit and collision margin. At the new root,
$B_{\widehat T}(U)=B_T(U)+b_T(U)=L(U)$, so
\[
 b_{\widehat T}(U)=0,\qquad
 \delta_{\widehat T}(U)=\delta_T(U)-b_T(U)=n(P(U)-1)>0.
\]
Since $2\le\abs U=\abs I-1$, the induction hypothesis bounds the last
integral by $C\prod_{i\in U}\norm{f_i}_{p_i}$. Multiplying by
$\norm{f_{i_0}}_\infty$ gives the unrestricted estimate on $T$ and
completes the induction.
\end{proof}

\begin{theorem}\label{thm:strict-cell}
Let $I\subseteq S$, $m=\abs I\ge2$, and $1<p_i\le\infty$ for $i\in I$.
Fix a nonempty cell $C_T\subseteq\mathcal X_I$ of
Lemma~\ref{lem:kruskal} with merge tree $T$. Suppose that
\begin{align}
 B(v)&<n(\abs v-1),\qquad b(v)>0
   &&\text{at every proper internal node }v,\label{eq:strict-cell-proper}\\
 B(I)&<n(m-1),\qquad b(I)\ge0.\label{eq:strict-cell-root}
\end{align}
For every ball $\Bball(z,R)$ and all $f_i\in L^{p_i}(\R^n)$ supported there,
\begin{equation}\label{eq:strict-cell-bound}
 \int_{C_T} K_I(x_I)\prod_{i\in I}\abs{f_i(x_i)}\dd x_I
 \le C R^{b(I)}\prod_{i\in I}\norm{f_i}_{p_i}.
\end{equation}
The constant depends only on $n$, the cell and the exponents.
If $b(I)=0$, the same estimate holds for arbitrary supports.
\end{theorem}

\begin{proof}
Let $\rho_v$ be the length of the edge accepted at merger $v$. All
edges on the accepted path between labels in $v$ have length at most
$\rho_v$. Hence $d_v\le(m-1)\rho_v$ by \eqref{eq:kruskal-comparison}.
For labels in different children of $v$, the last accepted edge on
their path is the edge at $v$. Thus
\[
  d_v/(m-1)\le \rho_v\le\abs{x_i-x_j}\le d_v,
\]
so $C_T\subseteq\mathcal G_T(m-1)$. For each internal node $v$ with
children $v_1,v_2$, set
\[
  \kappa_v=\sum_{\substack{i\in v_1\\j\in v_2}}\alpha_{ij}.
\]
Each pair of leaves in $v$ contributes to $B_T(v)$ exactly once, at its
lowest common ancestor. Hence $B_T(v)=B(v)$, $b_T(v)=b(v)$, and
$\delta_T(v)=n(\abs v-1)-B(v)$. For $i\in v_1$ and $j\in v_2$, the
two-sided distance comparison above gives
$\abs{x_i-x_j}^{-\alpha_{ij}}\le C d_v^{-\alpha_{ij}}$ for either sign
of $\alpha_{ij}$. Multiplying over all pairs yields $K_I(x_I)\le C W_T(x_I)$
on $C_T$. Theorem~\ref{thm:diameter-tree} on $\mathcal G_T(m-1)$ now
gives the result.
\end{proof}

Suppose that \ref{c:collision} holds, $b(S)\ge0$, and
$b(J)>0$ for every nonempty proper subset $J\subsetneq S$.
In particular, $b(\{i\})=n(1-1/p_i)>0$, so $p_i>1$
for every $i\in S$.
Theorem~\ref{thm:strict-cell} therefore applies on every
cell of Lemma~\ref{lem:kruskal}.
Summing over these finitely many cells gives
\eqref{eq:local-template} for $J=S$, since $\Delta_S$
has measure zero.
If $b(S)=0$, the same argument applies without any
support restriction.

In the proof of Theorem~\ref{thm:local}, a subset with zero free deficit
requires separate treatment only on cells whose merge tree contains it
as a proper node.

\section{Critical components and the local estimate}\label{sec:critical}

Recall that the kernel $K_J$ in \eqref{eq:local-kernel}
and the free deficit $b(J)$ involve only the off-diagonal
powers. Throughout this section, we consider nonnegative
functions $f_i\in L^{p_i}(\R^n)$ with $1\le p_i\le\infty$.
A singleton $\{i\}$ is free critical precisely when $p_i=1$.
Such a leaf can serve as the critical component
in the local argument.

The following estimate for sums over attachment scales follows
from the discrete H\"older--Brascamp--Lieb inequality of
\citet[Theorem~2.4]{BCCT10}. We give a direct proof to clarify
the role of zero deficits. The case $\delta_q=0$ will be used
again in Section~\ref{sec:globalization}.

\begin{lemma}\label{lem:zero-gap-sum}
Let $(T_1,\ldots,T_q)$ be an ordered partition of a finite
nonempty index set $T$ into nonempty blocks. For $i\in T$, let $1\leq p_i\leq\infty$ and let $H_i$ be a
nonnegative sequence in $\ell^{p_i}(\mathbb Z)$. Suppose
\[
 \delta_0=0,\qquad \delta_h\geq0\quad(1\leq h\leq q).
\]
Whenever $l<r$ are consecutive members of the zero set
$\{h\in\{0,\ldots,q\}:\delta_h=0\}$, assume that
\begin{equation}\label{eq:sequence-increment}
 \sum_{i\in T_{l+1}\cup\cdots\cup T_r}\frac1{p_i}\geq1.
\end{equation}
If $\delta_q=0$, then
\begin{equation}\label{eq:sequence-critical}
 \sum_{m_1\leq\cdots\leq m_q}
 2^{\sum_{h=1}^q(\delta_h-\delta_{h-1})m_h}
 \prod_{h=1}^q\prod_{i\in T_h}H_i(m_h)
 \leq C\prod_{i\in T}\norm{H_i}_{\ell^{p_i}}.
\end{equation}
If $\delta_q>0$, then, for every integer $M$,
\begin{equation}\label{eq:sequence-positive}
 \sum_{m_1\leq\cdots\leq m_q\leq M}
 2^{\sum_{h=1}^q(\delta_h-\delta_{h-1})m_h}
 \prod_{h=1}^q\prod_{i\in T_h}H_i(m_h)
 \leq C2^{\delta_qM}\prod_{i\in T}\norm{H_i}_{\ell^{p_i}}.
\end{equation}
The constant depends only on the fixed deficits and exponents.
\end{lemma}

\begin{proof}
	We first prove \eqref{eq:sequence-critical}. Summation by
	parts gives
	\begin{equation}\label{eq:sequence-parts}
		\sum_{h=1}^q(\delta_h-\delta_{h-1})m_h
		=-\sum_{h=1}^{q-1}\delta_h(m_{h+1}-m_h),
	\end{equation}
	since $\delta_0=\delta_q=0$.
	At each internal zero position $h$, drop the constraint
	$m_h\leq m_{h+1}$. By nonnegativity and Tonelli's theorem,
	the resulting sum factors into sums over the segments between
	consecutive zeros.
	
	Fix such a segment $l<r$ and write
	$T'=T_{l+1}\cup\cdots\cup T_r$.
	Fix the internal gaps
	$v_h=m_{h+1}-m_h\geq0$, $l<h<r$.
	Then $m_h=m+s_h$ for $l<h\leq r$, where $m=m_{l+1}$
	and the shifts $s_h$ are determined by the gaps.
	
	By \eqref{eq:sequence-increment},
	$Q:=\sum_{i\in T'}1/p_i\geq1$.
	Set $q_i=Qp_i$, with $q_i=\infty$ if $p_i=\infty$.
	Then $q_i\geq p_i$ and $\sum_{i\in T'}1/q_i=1$.
	H\"older's inequality, translation invariance and the inclusion
	$\ell^{p_i}\subseteq\ell^{q_i}$ give
	\begin{equation}\label{eq:sequence-holder}
		\sum_{m\in\mathbb Z}
		\prod_{h=l+1}^{r}\prod_{i\in T_h}H_i(m+s_h)
		\leq\prod_{i\in T'}\norm{H_i}_{\ell^{q_i}}
		\leq\prod_{i\in T'}\norm{H_i}_{\ell^{p_i}},
	\end{equation}
	uniformly in the gaps. Since $\delta_h>0$ for $l<h<r$,
	summing over these gaps contributes the finite factor
	\begin{equation}\label{eq:sequence-geometric}
		\prod_{h=l+1}^{r-1}\sum_{v_h=0}^{\infty}2^{-\delta_hv_h}
		=\prod_{h=l+1}^{r-1}(1-2^{-\delta_h})^{-1}.
	\end{equation}
	For adjacent zeros this is the empty product.
	Multiplying the segment estimates proves
	\eqref{eq:sequence-critical}.
	
	Suppose now that $\delta_q>0$. Append a singleton block
	$T_{q+1}=\{*\}$ and set
	\[
	\delta_{q+1}=0,\qquad p_*=1,\qquad
	H_*=\ind_{\{M\}}.
	\]
	The new final segment satisfies \eqref{eq:sequence-increment}
	because $1/p_*=1$. Apply \eqref{eq:sequence-critical} to the
	extended family. Since $\norm{H_*}_{\ell^1}=1$ and
	$H_*$ forces $m_{q+1}=M$, the resulting left-hand side is
	$2^{-\delta_qM}$ times that of \eqref{eq:sequence-positive}.
	This proves \eqref{eq:sequence-positive}, with a constant
	independent of $M$.
\end{proof}

\begin{proposition}
\label{prop:critical-core}
Let $k\geq2$, $1\leq p_i\leq\infty$ for $i\in S$, and suppose that
\begin{enumerate}
\item[(i)] $b(J)\geq0$ for every $J\subseteq S$;
\item[(ii)] if $\varnothing\ne U\subsetneq V\subseteq S$ and
      $b(U)=b(V)=0$, then $P(V\setminus U)\geq1$;
\item[(iii)] every nonempty proper subset $J\subsetneq S$ satisfies the
      uniform local estimate
\begin{equation}\label{eq:core-smaller-local}
 \int_{(\R^n)^J}K_J(x_J)\prod_{i\in J}g_i(x_i)\,\dd x_J
 \leq C_J r^{b(J)}\prod_{i\in J}\norm{g_i}_{p_i}
\end{equation}
      for every ball $\Bball(z,r)$ and all nonnegative
      functions $g_i$ supported there.
\end{enumerate}
\confedit{For each $x_S\in\mathcal X_S$, run the deterministic Kruskal
procedure of Lemma~\ref{lem:kruskal}, and define
\[
 E_{\mathrm{crit}}:=\left\{x_S\in\mathcal X_S:
 \begin{array}{l}
 \text{its merge hierarchy contains a node }\varnothing\ne U\subsetneq S\\
 \text{with }b(U)=0
 \end{array}\right\}.
\]}
The nodes include the singleton leaves. Then, for nonnegative
functions $f_i$ supported in $\Bball(z,R)$,
\begin{equation}\label{eq:critical-region}
 \int_{E_{\mathrm{crit}}}K_S(x_S)\prod_{i\in S}f_i(x_i)\,\dd x_S
 \leq C R^{b(S)}\prod_{i\in S}\norm{f_i}_{p_i}.
\end{equation}
The constant depends only on the fixed parameters and the finitely many
constants in \eqref{eq:core-smaller-local}.
\end{proposition}

\begin{proof}
Discard the Lebesgue null set $\Delta_S$ and partition its
complement $\mathcal X_S=(\R^n)^S\setminus\Delta_S$ into
the finitely many Borel cells of Lemma~\ref{lem:kruskal}.
On each cell the
ordered accepted edges and the merge hierarchy are fixed.  It suffices to
estimate a cell containing a proper critical component.  Choose one such
component $U$ and a representative label $u\in U$, with both choices
depending only on this cell.

Starting when $U$ is formed (at initialization for a singleton),
follow the component containing it until all labels have joined.
Let $J_1,\ldots,J_q$ be the successive incoming
components and let $R_h$ be the length of the accepted edge at the $h$th
attachment.  Thus
\[
 I_0=U,\qquad I_h=U\cup J_1\cup\cdots\cup J_h,
 \qquad I_q=S,
\]
and the nonempty $J_h$ partition $S\setminus U$.  In particular every
$J_h$ is a proper subset of $S$. 
Every unordered pair of labels is either contained in \(U\), contained in one of the \(J_h\), or has one endpoint in \(I_{h-1}\) and the other in \(J_h\) for a unique \(h\). Thus the kernel factors as
\[
K_S(x_S)
=K_U(x_U)\left(\prod_{h=1}^q K_{J_h}(x_{J_h})\right)
\left(\prod_{h=1}^q\prod_{i\in I_{h-1}}\prod_{j\in J_h}
\abs{x_i-x_j}^{-\alpha_{ij}}\right).
\]
\confedit{By the support assumption, we may restrict
the chosen cell to $\Bball(z,R)^S$.}
The accepted edge lengths are nondecreasing, so
\[
 0<R_1\leq\cdots\leq R_q<2R.
\]
For $i\in I_{h-1}$ and $j\in J_h$, the path from $i$ to $j$ in the
spanning tree formed by the accepted edges crosses the edge of length
$R_h$. All other edges on this path were accepted earlier. The
bottleneck is therefore $R_h$, even if an earlier edge has the same length.
Lemma~\ref{lem:kruskal} gives
\begin{equation}\label{eq:core-attachment-distance}
 R_h\leq\abs{x_i-x_j}\leq(k-1)R_h.
\end{equation}
This applies in particular to $i=u$. The argument does not require the shortest edge to lie in $U$.
Other components may already exist when $U$ is formed or may arise
between successive attachments to the component containing $U$.

Set
\[
c_h=\sum_{i\in I_{h-1}}\sum_{j\in J_h}\alpha_{ij}.
\]
For every real $\alpha$ and $d\in[R_h,(k-1)R_h]$,
\[
d^{-\alpha}\leq\max\{1,(k-1)^{-\alpha}\}R_h^{-\alpha}.
\]
Applying this bound to the crossing factors in the preceding factorization gives, on the original cell, 
\begin{equation}\label{eq:core-kernel-comparison}
	K_S(x_S)\leq C K_U(x_U)
	\prod_{h=1}^q R_h^{-c_h}K_{J_h}(x_{J_h}).
\end{equation}
Here \(C\) depends only on \(k\) and the pair exponents.

Let $d_k$ be the least integer such that $2^{d_k}\ge 2k$.
For $m\in\mathbb Z$ and $\xi\in\R^n$, set
\[
D_m(\xi)=\{y:2^m\le\abs{y-\xi}<2^{m+d_k}\},
\qquad
H_i^\xi(m)=\norm{f_i\ind_{D_m(\xi)}}_{p_i}
\quad(i\in S).
\]
Choose $M\in\mathbb Z$ with $2^M\le 2R<2^{M+1}$
and subdivide the cell according to
$2^{m_h}\le R_h<2^{m_h+1}$.
Then $m_1\le\cdots\le m_q\le M$.
By \eqref{eq:core-attachment-distance}, for $j\in J_h$
we have
\[
2^{m_h}\le\abs{x_j-x_u}
<(k-1)2^{m_h+1}\le 2^{m_h+d_k},
\]
so $x_j\in D_{m_h}(x_u)$.

Each $y\ne\xi$ belongs to exactly $d_k$ of the annuli
$D_m(\xi)$. Consequently,
\begin{equation}\label{eq:core-annular-norms}
	\norm{H_i^\xi}_{\ell^{p_i}}
	=d_k^{1/p_i}\norm{f_i}_{p_i}.
\end{equation}
For $p_i<\infty$, Tonelli's theorem gives
\[
\sum_{m\in\mathbb Z}H_i^\xi(m)^{p_i}
=\int_{\R^n}\abs{f_i(y)}^{p_i}
\sum_{m\in\mathbb Z}\ind_{D_m(\xi)}(y)\,\dd y
=d_k\norm{f_i}_{p_i}^{p_i}.
\]
For $p_i=\infty$, the annuli form a countable cover of
$\R^n\setminus\{\xi\}$, so
$\sup_m H_i^\xi(m)=\norm{f_i}_\infty$.

For each $m$, the map $\xi\mapsto H_i^\xi(m)$ is measurable.
Indeed, choose a Borel representative of $f_i$.
Since $(\xi,y)\mapsto\ind_{D_m(\xi)}(y)$ is Borel measurable,
Tonelli's theorem gives the assertion for $p_i<\infty$.
For $p_i=\infty$ and $t\ge0$,
\[
H_i^\xi(m)>t
\quad\Longleftrightarrow\quad
\int_{D_m(\xi)}\ind_{\{\abs{f_i}>t\}}(y)\,\dd y>0.
\]
The integral on the right is measurable in $\xi$
by Tonelli's theorem.

Fix $x_U\in\Bball(z,R)^U$ and take $\xi=x_u$.
Consider the part of the chosen cell where
$2^{m_h}\le R_h<2^{m_h+1}$ for $1\le h\le q$.
First apply \eqref{eq:core-kernel-comparison} there and use
$R_h^{-c_h}\leq2^{\abs{c_h}}2^{-m_hc_h}$.  Then enlarge the exterior
domain by retaining only $x_i\in D_{m_h}(x_u)$ for $i\in J_h$.
The original supports remain in the functions.  The enlarged domain is
a Cartesian product over the disjoint blocks, so nonnegativity and
Tonelli's theorem show that the exterior integral of
$K_S(x_S)\prod_{i\in S\setminus U}f_i(x_i)$ at these fixed scales is
bounded by
\[
 C K_U(x_U)\prod_{h=1}^q\left[
  2^{-m_hc_h}\int_{D_{m_h}(x_u)^{J_h}}K_{J_h}(x_{J_h})
                     \prod_{i\in J_h}f_i(x_i)\,\dd x_{J_h}\right],
\]
with the fixed factors $2^{\abs{c_h}}$ absorbed into $C$.

Each $J_h$ is a nonempty proper subset of $S$.
For $i\in J_h$, the function $f_i\ind_{D_{m_h}(x_u)}$
is supported in $\Bball(x_u,2^{m_h+d_k})$
and has $L^{p_i}$ norm $H_i^{x_u}(m_h)$.
Thus \eqref{eq:core-smaller-local} gives
\[
\int_{D_{m_h}(x_u)^{J_h}}K_{J_h}(x_{J_h})
\prod_{i\in J_h}f_i(x_i)\,\dd x_{J_h}
\le C_{J_h}2^{(m_h+d_k)b(J_h)}
\prod_{i\in J_h}H_i^{x_u}(m_h).
\]
Substitute these bounds into the preceding product and absorb the fixed
factors $C_{J_h}2^{d_kb(J_h)}$ into $C$.  Each configuration determines
a unique dyadic scale tuple.  Summing over
$m_1\leq\cdots\leq m_q\leq M$ therefore bounds the entire exterior
integral for the chosen cell, with $x_U$ still fixed, by $C K_U(x_U)$
times
\begin{equation}\label{eq:core-scale-sum}
 \sum_{m_1\leq\cdots\leq m_q\leq M}
 2^{\sum_{h=1}^q[b(J_h)-c_h]m_h}
 \prod_{h=1}^q\prod_{i\in J_h}H_i^{x_u}(m_h).
\end{equation}
The exact identities
\[
 L(I_h)=L(I_{h-1})+L(J_h),\qquad
 B(I_h)=B(I_{h-1})+B(J_h)+c_h
\]
show that $b(J_h)-c_h=b(I_h)-b(I_{h-1})$.

Apply Lemma~\ref{lem:zero-gap-sum} with blocks $T_h=J_h$ and
$\delta_h=b(I_h)$.  The initial deficit is $b(U)=0$, all deficits are
nonnegative, and the terminal deficit is $b(S)$.  If $l<r$ are consecutive
zero positions, then $\varnothing\ne U\subseteq I_l\subsetneq I_r$.
Assumption~(ii) applies also when $I_l=U$ is a singleton, and gives
\[
 \sum_{i\in J_{l+1}\cup\cdots\cup J_r}\frac1{p_i}
 =P(I_r\setminus I_l)\geq1.
\]
If $b(S)=0$, discard the upper scale bound in
\eqref{eq:core-scale-sum} and use \eqref{eq:sequence-critical}.
If $b(S)>0$, use \eqref{eq:sequence-positive} and
$2^{b(S)M}\le(2R)^{b(S)}$. In either case, the sum in
\eqref{eq:core-scale-sum} is bounded by
\[
C R^{b(S)}\prod_{i\notin U}\norm{H_i^{x_u}}_{\ell^{p_i}}
=C R^{b(S)}d_k^{P(S\setminus U)}
\prod_{i\notin U}\norm{f_i}_{p_i}
\]
by \eqref{eq:core-annular-norms}.
We absorb the fixed factor $d_k^{P(S\setminus U)}$ into
$C$. The bound is uniform in $x_U$.

The exterior integral is therefore bounded by this expression times
$K_U(x_U)$. Multiply by $\prod_{i\in U}f_i(x_i)$ and integrate in $x_U$ over
$\Bball(z,R)^U$. When $\abs{U}\geq2$,
\eqref{eq:core-smaller-local} yields
\[
 \int_{(\R^n)^U}K_U(x_U)\prod_{i\in U}f_i(x_i)\,\dd x_U
 \leq C_U R^{b(U)}\prod_{i\in U}\norm{f_i}_{p_i}
 =C_U\prod_{i\in U}\norm{f_i}_{p_i}.
\]
When $U=\{u\}$, the identity $b(U)=n(1-1/p_u)=0$ gives $p_u=1$.
Since $K_U=1$, the remaining core integral is exactly $\norm{f_u}_1$.
In both cases, the integral over the chosen cell is at most
$C R^{b(S)}\prod_{i\in S}\norm{f_i}_{p_i}$.

Nonnegativity permits the domain enlargements, and
Tonelli's theorem justifies the changes in the order
of integration and summation.
Summing over the finitely many cells in
$E_{\mathrm{crit}}$ proves \eqref{eq:critical-region}.

\end{proof}

\begin{theorem}\label{thm:local}
Let $k\geq2$, $1\leq p_i\leq\infty$ for every $i\in S$, and let the pair exponents
$\alpha_{ij}=\alpha_{ji}$ be real. Suppose that
\begin{enumerate}
\item[(i)] $B(J)<n(\abs{J}-1)$ whenever $J\subseteq S$ and $\abs{J}\geq2$;
\item[(ii)] $b(J)\geq0$ for every $J\subseteq S$;
\item[(iii)] $P(V\setminus U)\geq1$ whenever
      $\varnothing\ne U\subsetneq V\subseteq S$ and $b(U)=b(V)=0$.
\end{enumerate}
Then for every ball $\Bball(z,R)$ and all
$f_i\in L^{p_i}(\R^n)$ supported there, we have
\begin{equation}\label{eq:complete-local-bound}
 \int_{(\R^n)^S}K_S(x_S)\prod_{i\in S}\abs{f_i(x_i)}\,\dd x_S
 \leq C R^{b(S)}\prod_{i\in S}\norm{f_i}_{p_i}.
\end{equation}
The constant depends only on $n,k$ and the exponents.
If $b(S)=0$, the same estimate holds without any
support restriction.
\end{theorem}

\begin{proof}
We prove the local estimate by strong induction on the number of labels, allowing arbitrary Lebesgue exponents
in $[1,\infty]$ and real pair powers at each stage.
In the one-label auxiliary case $J=\{i\}$, we have $K_J=1$ and
$b(J)=n(1-1/p_i)$.  H\"older's inequality on the ball gives
\begin{equation}\label{eq:singleton-local}
 \int_{\Bball(z,R)}\abs{f_i(x)}\,\dd x
 \leq\omega_n^{1-1/p_i}R^{b(\{i\})}\norm{f_i}_{p_i},
\end{equation}
where $\omega_n$ is the volume of the unit ball.


Now let $k\geq2$ and assume the local estimate for
every smaller number of functions.
Every nonempty proper subset $J\subsetneq S$ inherits the three stated
conditions: for $H\subseteq J$, all of $P(H),L(H),B(H),b(H)$ are
unchanged upon restriction to $J$, and every nested pair in $J$
is also a nested pair in $S$.  After relabeling, the induction hypothesis
gives \eqref{eq:core-smaller-local} for every such $J$, with constants
independent of center and radius.  Singletons use
\eqref{eq:singleton-local}.

Use the same deterministic tie convention in the cell decomposition of
Lemma~\ref{lem:kruskal}, Theorem~\ref{thm:strict-cell}, and
Proposition~\ref{prop:critical-core}. A cell whose hierarchy contains a
nonempty proper node $U$ with $b(U)=0$, including a singleton leaf, lies in
$E_{\mathrm{crit}}$.  Proposition~\ref{prop:critical-core} bounds the
union of all these cells, since its smaller-subset hypotheses have just
been supplied by induction.

\confedit{On every cell contained in $\mathcal X_S\setminus E_{\mathrm{crit}}$,}
each nonempty proper node $v$ has $b(v)\ne0$,
and condition~(ii) makes this deficit strictly positive.
Since $k\geq2$, every leaf is a proper node of the merge tree.
At each leaf the strict inequality
$n(1-1/p_i)>0$ gives $1<p_i\leq\infty$. Condition~(i)
supplies the strict collision inequality at every internal node,
including the root, and condition~(ii) also gives $b(S)\geq0$.
Theorem~\ref{thm:strict-cell} therefore estimates each such cell by the
right-hand side of \eqref{eq:complete-local-bound}. The strict
inequality $b(v)>0$ in \eqref{eq:strict-cell-proper} is required
only at proper internal nodes of the merge tree of the cell.
Thus a critical subset that is not a node of this tree does not
prevent us from applying the theorem on this cell. These two
alternatives exhaust the finite cell partition and complete the
induction.

Finally, suppose $b(S)=0$ and let
$f_i\in L^{p_i}(\R^n)$ have arbitrary supports.
Apply \eqref{eq:complete-local-bound} to
$\abs{f_i}\ind_{\Bball(0,R)}$ for $i\in S$.
Since $R^{b(S)}=1$ and
\[
\norm{f_i\ind_{\Bball(0,R)}}_{p_i}
\le \norm{f_i}_{p_i},
\]
the right-hand side is bounded by
$C\prod_{i\in S}\norm{f_i}_{p_i}$ independently of $R$,
including when some $p_i=\infty$.
As $R\to\infty$, the nonnegative integrands increase to
$K_S(x_S)\prod_{i\in S}\abs{f_i(x_i)}$.
The monotone convergence theorem gives the asserted
estimate with the same constant.
\end{proof}
\section{Attachment to the origin and the characterization}\label{sec:globalization}

The preceding local estimate controls the free clusters.
We now incorporate the weights at the origin by adapting
the argument of Proposition~\ref{prop:critical-core}.
We follow the component containing the fixed origin through
the merge tree. This component initially contains no free
labels, and the diagonal weights contribute to the powers
of the attachment scales. The resulting sum is governed by
the anchored deficits.

\begin{proof}[Proof of Theorem~\ref{thm:main}]
Necessity was proved in Section~\ref{sec:necessity}.
For sufficiency, assume the six conditions of the theorem.

We first verify the local estimate
\eqref{eq:local-template} for every nonempty $J\subseteq S$,
including $J=S$. For a singleton, this follows from
\eqref{eq:singleton-local}. If $\abs J\geq2$, conditions
\ref{c:collision}, \ref{c:free} and~\ref{c:fc} are inherited
by restriction to $J$, since the quantities $P(H)$, $L(H)$,
$B(H)$ and $b(H)$ are unchanged for every $H\subseteq J$.
Thus Theorem~\ref{thm:local} gives
\eqref{eq:local-template}. Since there are only finitely many
such $J$, all the local constants depend only on the fixed
parameters.

To prove \eqref{eq:main-bound}, we may assume that each $f_i$
is nonnegative. We discard the Lebesgue null set $\Delta_S^0$.
For $x_S\in\mathcal X_S^0$, we apply Lemma~\ref{lem:kruskal}
to the $k+1$ labelled points
\[
 y_0=0,\qquad y_i=x_i\quad(i\in S).
\]
The origin is used only for the geometry, and $y_0$ is never
integrated. On each of the finitely many Borel cells
\confedit{of $\mathcal X_S^0$}, both the spanning tree formed by the
accepted edges and the ordered merge hierarchy are fixed. For these
$k+1$ points, the lemma compares each pairwise distance with the
bottleneck along the corresponding path in the spanning tree
within a factor of $k$, even when edge lengths tie.

Fix such a cell and follow the component containing the label $0$.
Let $J_h$ be the nonempty component of free labels attaching to it at the $h$th
enlargement, and let $R_h$ be that accepted edge's length.  The sets
$J_1,\ldots,J_q$ form an ordered partition of $S$, and
\[
 I_0=\varnothing,\qquad I_h=J_1\cup\cdots\cup J_h,
 \qquad I_q=S,\qquad 0<R_1\leq\cdots\leq R_q.
\]
At the $h$th enlargement, every label in $J_h$ first joins the origin
component.  Likewise, each pair with one label in $I_{h-1}$ and the
other in $J_h$ first shares a component at that enlargement.  The
relevant bottleneck is consequently $R_h$, so
\begin{align}
 R_h&\leq\abs{x_i}\leq kR_h
       &&(i\in J_h),\label{eq:origin-radial-comparison}\\
 R_h&\leq\abs{x_i-x_j}\leq kR_h
       &&(i\in I_{h-1},\ j\in J_h).
       \label{eq:origin-cross-comparison}
\end{align}

Put
\[
 c_h=D(J_h)+\sum_{i\in I_{h-1}}\sum_{j\in J_h}\alpha_{ij}.
\]
For any real $t$, two positive quantities with ratio in $[1,k]$ have
their $-t$ powers comparable within a factor $k^{\abs{t}}$.  Apply this
observation separately to all the diagonal and crossing factors in
\eqref{eq:origin-radial-comparison} and
\eqref{eq:origin-cross-comparison}.  It gives the following majorant on
the actual cell:
\begin{equation}\label{eq:origin-kernel-majorant}
 \prod_{i\in S}\abs{x_i}^{-\alpha_{ii}}K_S(x_S)
 \leq C\prod_{h=1}^q R_h^{-c_h}K_{J_h}(x_{J_h}).
\end{equation}
Every diagonal power belongs to exactly one $D(J_h)$. If $i$ and $j$ belong to different blocks, say $i\in J_g$ and
$j\in J_h$ with $g<h$, then $\alpha_{ij}$ occurs in the double
sum defining $c_h$.
If both belong to $J_h$, the factor
$\abs{x_i-x_j}^{-\alpha_{ij}}$ remains in $K_{J_h}$. Thus
\eqref{eq:origin-kernel-majorant} counts every original factor exactly
once and imposes no positivity assumption on its exponent.

Use the annuli and sequences from the proof of
Proposition~\ref{prop:critical-core} with center $\xi=0$.
Write $D_m=D_m(0)$ and $H_i(m)=H_i^0(m)$.
Then \eqref{eq:core-annular-norms} gives
\begin{equation}\label{eq:origin-sequence-norms}
	\norm{H_i}_{\ell^{p_i}}=d_k^{1/p_i}\norm{f_i}_{p_i}.
\end{equation}
Subdivide the cell according to
$2^{m_h}\leq R_h<2^{m_h+1}$.  Its scale indices satisfy
$m_1\leq\cdots\leq m_q$, and
\eqref{eq:origin-radial-comparison} puts every $x_i$, $i\in J_h$, in
$D_{m_h}$.  Also $R_h^{-c_h}\leq2^{\abs{c_h}}2^{-m_hc_h}$.
We first use \eqref{eq:origin-kernel-majorant} and the preceding
dyadic bound on the original cell. We then enlarge the domain of
integration to the product of the bands $D_{m_h}^{J_h}$.

The integral now factors over the blocks.
For $i\in J_h$, the function $f_i\ind_{D_{m_h}}$
is supported in $\Bball(0,2^{m_h+d_k})$
and has $L^{p_i}$ norm $H_i(m_h)$.
By \eqref{eq:local-template},
\[
\int_{D_{m_h}^{J_h}}K_{J_h}(x_{J_h})
\prod_{i\in J_h}f_i(x_i)\,\dd x_{J_h}
\le C_{J_h}2^{(m_h+d_k)b(J_h)}
\prod_{i\in J_h}H_i(m_h).
\]
We now sum over the ordered scales and absorb the fixed factors
into $C$. The integral over the cell is at most $C$ times
\begin{equation}\label{eq:origin-scale-sum}
	\sum_{m_1\leq\cdots\leq m_q}
	2^{\sum_{h=1}^q[b(J_h)-c_h]m_h}
	\prod_{h=1}^q\prod_{i\in J_h}H_i(m_h).
\end{equation}
By the definition of $c_h$,
\[
b(J_h)-c_h=a(I_h)-a(I_{h-1}).
\]
Put $\delta_h=a(I_h)$ for $0\leq h\leq q$.
By definition, $\delta_0=a(\varnothing)=0$.
Condition~\ref{c:scale} gives $\delta_q=a(S)=0$,
and \ref{c:anchor} gives $\delta_h\geq0$ for every $h$.
Let $l<r$ be consecutive zero positions. Since $I_l\subsetneq I_r$
and $a(I_l)=a(I_r)=0$, condition~\ref{c:ac} gives
\[
 \sum_{i\in J_{l+1}\cup\cdots\cup J_r}\frac1{p_i}
 =P(I_r\setminus I_l)\geq1.
\]
The argument includes $l=0$ and $r=q$, since $I_0=\varnothing$
and $I_q=S$. In particular, if $q=1$, condition~\ref{c:ac} for
$(\varnothing,S)$ gives $P(S)\geq1$. In this case $J_1=S$, so
we need the local estimate \eqref{eq:local-template} for $J=S$.

All the hypotheses of Lemma~\ref{lem:zero-gap-sum}
are now satisfied with $T_h=J_h$ and $\delta_h=a(I_h)$.
By \eqref{eq:sequence-critical}, the sum in
\eqref{eq:origin-scale-sum} is at most
$C\prod_{i\in S}\norm{H_i}_{\ell^{p_i}}$.
By \eqref{eq:origin-sequence-norms},
\[
\prod_{i\in S}\norm{H_i}_{\ell^{p_i}}
=d_k^{P(S)}\prod_{i\in S}\norm{f_i}_{p_i}.
\]
Absorbing $d_k^{P(S)}$ into $C$, we obtain the bound
$C\prod_{i\in S}\norm{f_i}_{p_i}$ on the chosen cell.

We sum these estimates over the finitely many cells to obtain
\eqref{eq:main-bound}. The constant depends only on $n$, $k$,
the Lebesgue exponents and $A$. Tonelli's theorem justifies all
rearrangements because the integrands are nonnegative.

For real- or complex-valued functions $f_i\in L^{p_i}(\R^n)$,
we apply the estimate to $\abs{f_1},\ldots,\abs{f_k}$.
It follows that the integral defining $\Lambda_A(f_1,\ldots,f_k)$
converges absolutely.
\end{proof}

\appendix
\section{Explicit forms of the characterization}\label{sec:explicit}

\subsection{Three and four functions}\label{subsec:three-four}

For $k=3$ and $1<p_i\le\infty$, Theorem~\ref{thm:main} takes the
following explicit form. In the interior range, \eqref{t:pair-free}
and its strictness clause supplement conditions (3.1)--(3.7) of
\citet[Section~3, Theorem~1]{ZXW26}.

\begin{corollary}\label{cor:trilinear}
Let $1<p_i\le\infty$ for $i=1,2,3$, and let
$A=(\alpha_{ij})_{1\le i,j\le3}$ be a real symmetric matrix.
Then the trilinear inequality~\eqref{eq:main-bound} holds if and only
if the conditions
\begin{gather}
 \frac1{p_1}+\frac1{p_2}+\frac1{p_3}
 +\frac{\alpha_{11}+\alpha_{22}+\alpha_{33}}n
 +\frac{\alpha_{12}+\alpha_{13}+\alpha_{23}}n=3,
 \label{t:scale}\\
 \frac1{p_1}+\frac1{p_2}+\frac1{p_3}\ge1,
 \label{t:reciprocal-sum}\\
 \alpha_{11}+\alpha_{22}+\alpha_{33}\ge0,
 \label{t:diagonal-sum}\\
 \alpha_{ij}<n\qquad(i\ne j),
 \label{t:pair-collision}\\
 \alpha_{ii}<\frac n{p_i'}\qquad(i=1,2,3),
 \label{t:singleton-anchor}\\
 \alpha_{ii}+\sum_{j\ne i}\alpha_{ij}>\frac n{p_i'}
 \qquad(i=1,2,3),
 \label{t:row}\\
 \alpha_{12}+\alpha_{13}+\alpha_{23}<2n,
 \label{t:full-collision}\\
 \alpha_{ij}\le n\left(2-\frac1{p_i}-\frac1{p_j}\right)
 \qquad(i\ne j)
 \label{t:pair-free}
\end{gather}
hold simultaneously, with strict inequality in~\eqref{t:pair-free}
whenever $\alpha_{11}+\alpha_{22}+\alpha_{33}=0$.
Here $1/p_i+1/p_i'=1$, and all pair conditions are required for
distinct $i,j\in\{1,2,3\}$. When
$\alpha_{11}+\alpha_{22}+\alpha_{33}>0$, equality in
\eqref{t:pair-free} is allowed provided that the other conditions hold.
\end{corollary}
\begin{proof}
Assume \ref{c:scale}--\ref{c:fc}. Homogeneity gives
\eqref{t:scale}, and the collision inequalities give
\eqref{t:pair-collision} and~\eqref{t:full-collision}.
Since $b(S)=D(S)$, condition~\ref{c:free} gives
\eqref{t:diagonal-sum}. Applying~\ref{c:ac} to
$\varnothing\subsetneq S$ gives~\eqref{t:reciprocal-sum}.
Remark~\ref{rem:immediate} gives~\eqref{t:singleton-anchor}
and~\eqref{t:row}. For $i\ne j$, \ref{c:free} gives
\[
b(\{i,j\})=L_i+L_j-\alpha_{ij}\ge0,
\]
which is \eqref{t:pair-free}.
If $D(S)=0$, then $b(S)=0$.
Equality in \eqref{t:pair-free} would give $b(\{i,j\})=0$,
so \ref{c:fc} would require $1/p_\ell\ge1$ for the
remaining index $\ell$, a contradiction. This proves the strictness clause.

Conversely, assume~\eqref{t:scale}--\eqref{t:pair-free}, including
the strictness clause. The scaling and collision
requirements~\ref{c:scale} and~\ref{c:collision} follow immediately.
Condition~\eqref{t:singleton-anchor} makes every singleton anchored
deficit positive. For distinct $i,j,\ell$, homogeneity gives
\[
 a(\{i,j\})
 =\alpha_{\ell\ell}+\alpha_{\ell i}+\alpha_{\ell j}-L_\ell>0
\]
by~\eqref{t:row}. Thus all nonempty proper anchored deficits are
positive and $a(S)=0$. This proves~\ref{c:anchor} and shows that the only anchored
critical sets are $\varnothing$ and $S$.
For this pair, condition~\ref{c:ac} reduces to
\eqref{t:reciprocal-sum}.
We have $b(\{i\})=L_i>0$ for each $i$,
$b(\{i,j\})\ge0$ for $i\ne j$ by \eqref{t:pair-free},
and $b(S)=D(S)\ge0$ by \eqref{t:diagonal-sum}.
This proves \ref{c:free}.
The only inclusions relevant to \ref{c:fc} have
$\abs U=2$ and $V=S$.
If $D(S)>0$, then $b(S)>0$.
If $D(S)=0$, the strictness clause gives
$b(\{i,j\})>0$ for all $i\ne j$.
Thus \ref{c:fc} holds in either case.
\end{proof}

For nonnegative kernel exponents and $1<p_i<\infty$, the conditions
reduce to those of \citet[Corollary~1.6]{Zhou27}. Indeed, $D(S)\ge0$
is automatic and the preceding proof gives $b(\{i,j\})\ge a(\{i,j\})>0$, so
\eqref{t:pair-free} holds strictly for every pair.

\begin{corollary}\label{prop:four-reduction}
For $k=4$ and $1<p_i\le\infty$ for all $i$, the conditions of
Theorem~\ref{thm:main} are equivalent to the following seven conditions.
\begin{enumerate}[label=\textnormal{(F\arabic*)},ref=F\arabic*]
\item $a(S)=0$, $P(S)\ge1$ and $D(S)\ge0$.
\item $B(J)<n(\abs J-1)$ whenever $\abs J\ge2$.
\item $\alpha_{ii}<L_i$ for every $i$.
\item Every two-element set $J$ satisfies either $a(J)>0$, or
$a(J)=0$ together with $P(J)\ge1$ and $P(S\setminus J)\ge1$.
\item $\alpha_{ii}+\sum_{j\ne i}\alpha_{ij}>L_i$ for every $i$.
\item $b(J)\ge0$ for every $J$ with $\abs J\ge2$.
\item If $U\subsetneq V\subseteq S$, $\abs U\ge2$ and
$b(U)=b(V)=0$, then $P(V\setminus U)\ge1$.
\end{enumerate}
\end{corollary}
\begin{proof}
Assume \ref{c:scale}--\ref{c:fc}.
The first item follows from \ref{c:scale} and
Remark~\ref{rem:immediate}.
The same remark gives the third and fifth items.
If $\abs J=2$ and $a(J)=0$, we apply \ref{c:ac} to
$\varnothing\subsetneq J$ and $J\subsetneq S$.
This gives $P(J)\ge1$ and $P(S\setminus J)\ge1$,
respectively, as required in the fourth item.
The other items follow directly from Theorem~\ref{thm:main}.

Conversely, the third item makes every singleton anchored deficit
positive. Homogeneity and the fifth item give
\[
 a(S\setminus\{i\})=
 \alpha_{ii}+\sum_{j\ne i}\alpha_{ij}-L_i>0,
\]
so every three-element anchored deficit is positive.
Together with the fourth item and $a(S)=0$, this proves
\ref{c:anchor}.

Every nonempty proper anchored critical set has two
elements, so no two such sets are strictly nested.
Hence the only possible nested pairs of anchored
critical sets are
\[
(\varnothing,S),\qquad(\varnothing,J),\qquad(J,S),
\]
where $J$ is a two-element anchored critical set.
The corresponding increment conditions are precisely
the reciprocal inequalities in the first and fourth items.
The singleton free deficits are $L_i>0$, and the sixth
item supplies the remaining free-deficit bounds.
All other conditions of Theorem~\ref{thm:main} are
explicitly included in the list.
\end{proof}

For $k=4,5,6$ with nonnegative kernel exponents and $1<p_i<\infty$,
see \citet[Corollary~1.8]{Zhou27}.

\subsection{Endpoint estimates when at least
	\texorpdfstring{$k-1$}{k-1} exponents equal one}
\label{subsec:many-l1}

Since $b(\{i\})=n(1-1/p_i)$, a singleton $\{i\}$ is
free critical if and only if $p_i=1$.
The following corollary characterizes boundedness when
at least $k-1$ singletons are free critical.

\begin{corollary}\label{cor:many-l1}
\begin{enumerate}[label=\textnormal{(\roman*)}]
\item If $p_i=1$ for every $i\in S$, then~\eqref{eq:main-bound} holds if
and only if $\alpha_{ij}=0$ for every $i,j\in S$.
\item Suppose that exactly one exponent $p_i$ exceeds one. Relabel the
indices so that $1<p_k\le\infty$ and $p_i=1$ for $i\ne k$. Recall that
$L_k=n(1-1/p_k)$, with $L_k=n$ when $p_k=\infty$. Then
\eqref{eq:main-bound} holds if and only if the following conditions are satisfied.
\begin{enumerate}[label=\textnormal{(\alph*)}]
\item $\alpha_{ij}\le0$ for $i,j\in S\setminus\{k\}$, including $i=j$.
\item $D(S)+B(S)=L_k$.
\item For every $J\subseteq S$ containing $k$,
\[
 B(J)\le L_k,\qquad D(J)+B(J)\le L_k.
\]
Writing $I=J\setminus\{k\}$, the first inequality must be strict if
$B(I)=0$, and the second must be strict if $D(I)+B(I)=0$.
Here $D(\varnothing)=B(\varnothing)=0$.
\end{enumerate}
In particular, $0\le\alpha_{ik}<L_k$ for every $i\in S$, including $i=k$.
\end{enumerate}
\end{corollary}

For example, when $k=3$, the second inequality in \textup{(c)} on
$J=\{i,3\}$ reads $\alpha_{ii}+\alpha_{i3}+\alpha_{33}\le L_3$ for
$i=1,2$, with strict inequality if $\alpha_{ii}=0$. The first inequality
on $J=S$ reads $\alpha_{12}+\alpha_{13}+\alpha_{23}\le L_3$, with strict
inequality if $\alpha_{12}=0$. When $k=4$, the first inequality on $J=S$
shows that equality $\alpha_{14}+\alpha_{24}+\alpha_{34}=L_4$ requires
at least one of $\alpha_{12},\alpha_{13},\alpha_{23}$ to be negative.

\begin{proof}[Proof of Corollary~\ref{cor:many-l1}]
If all $p_i=1$, then $L(J)=0$ for every $J\subseteq S$. The singleton
bounds $a(\{i\})\ge0$ and the two-point bounds $b(\{i,j\})\ge0$ give
$\alpha_{ii}\le0$ and $\alpha_{ij}\le0$ for $i\ne j$, respectively.
Scaling gives $D(S)+B(S)=0$, so every entry of $A$ vanishes. Conversely,
if $A=0$, the integral in~\eqref{eq:main-bound} factors as
$\prod_{i\in S}\norm{f_i}_1$.

Now suppose $1<p_k\le\infty$ and $p_i=1$ for $i\ne k$. For
$I\subseteq S\setminus\{k\}$ we have $L(I)=0$. On these sets,
\ref{c:anchor} and~\ref{c:free} are equivalent to \textup{(a)}. Indeed, singletons and pairs give the entrywise inequalities, and summing
nonpositive entries gives the bounds for every $I$. For $k\in J$ we
have $L(J)=L_k$, so \ref{c:scale} gives \textup{(b)}, and
\ref{c:free} and~\ref{c:anchor} give the two weak inequalities in
\textup{(c)}.

It remains to identify the strict inequalities. Any increment containing
an index $i\ne k$ has reciprocal-exponent sum at least one, whereas
$P(\{k\})=1/p_k<1$. 
Thus it suffices to check \ref{c:ac} and~\ref{c:fc}
for nested pairs $I\subsetneq J$ with
$J\setminus I=\{k\}$.
Since
$a(I)=-D(I)-B(I)$, an anchored critical $I$ requires $a(J)>0$.
This gives precisely the strictness clause for the second inequality in
\textup{(c)}, including $I=\varnothing$. For $I\ne\varnothing$,
$b(I)=-B(I)$ gives the corresponding clause for the first inequality.
When $I=\varnothing$, that clause holds automatically since
$B(\{k\})=0<L_k$.

Conversely, \textup{(a)}--\textup{(c)} also imply the collision
condition~\ref{c:collision}. Let $|J|\ge2$. If $k\notin J$, then
$B(J)\le0<n(|J|-1)$. If $J=\{i,k\}$, the first inequality in
\textup{(c)} is strict because $B(\{i\})=0$, so $B(J)<L_k\le n$.
If $k\in J$ and $|J|\ge3$, then $B(J)\le L_k\le n<n(|J|-1)$.
All conditions of Theorem~\ref{thm:main} have now been verified.

Finally, the strict inequalities for $J=\{k\}$ and $J=\{i,k\}$ give
$\alpha_{kk}<L_k$ and $\alpha_{ik}<L_k$ for $i\ne k$, respectively.
To see the lower bounds, note that $B(S)\le L_k=D(S)+B(S)$ implies
$D(S)\ge0$. All diagonal entries except possibly $\alpha_{kk}$
are nonpositive, so $\alpha_{kk}\ge0$. For $i\ne k$, subtract the
anchored sum $D(S\setminus\{i\})+B(S\setminus\{i\})\le L_k$ from the
scaling identity in \textup{(b)} to obtain
$\alpha_{ii}+\sum_{j\ne i}\alpha_{ij}\ge0$. Every summand except
possibly $\alpha_{ik}$ is nonpositive, which gives $\alpha_{ik}\ge0$.
\end{proof}

For three functions, the all-$L^1$ conclusion agrees with
Zhou, Xu and Wu~\citeyearpar[Theorem~5]{ZXW26}. After relabeling, their
$L^\infty\times L^1\times L^1$ family \citep[Theorem~4]{ZXW26}
attains the free bound $B(S)=n$ with $\alpha_{13}+\alpha_{23}>n$,
and the anchored bounds $D(\{i,3\})+B(\{i,3\})=n$ with
$\alpha_{33}+\alpha_{i3}>n$ for $i=1,2$.

\backmatter
\section*{Statements and Declarations}
\subsection*{Funding}
The authors received no funding for this work.

\subsection*{Competing interests}
The authors declare that they have no competing interests.


\subsection*{Author contributions and use of AI-assisted tools}

Through their discussions, the authors initially identified the
necessary and sufficient conditions for \eqref{eq:main-bound}
to hold when $1<p_i<\infty$ for every $i\in S$.
The authors subsequently used Pharos, an automated mathematical
reasoning system, to assist in developing proofs
of the Lebesgue endpoint estimates. These estimates enabled the
authors to extend the characterization to the full range
$1\le p_i\le\infty$.
Hanwei Yang took the lead in proving necessity, and all three
authors jointly proved sufficiency. All authors reviewed the
entire manuscript and take joint responsibility for its contents.

\subsection*{Data availability}
No datasets were generated or analysed in this study.

\end{document}